\documentclass[11pt,a4paper]{article}
\usepackage[left=29mm,right=29mm,top=26mm,bottom=26mm,headheight=14pt,headsep=7mm,footskip=13mm]{geometry}
\usepackage[T1]{fontenc}
\usepackage{lmodern}
\usepackage{amsmath,amssymb,amsthm}
\usepackage[expansion=false]{microtype}
\usepackage{xcolor,fancyhdr}
\definecolor{ink}{RGB}{22,56,87}
\makeatletter
\def\hyper@nopatch@bib{}
\makeatother
\usepackage[colorlinks=true,linkcolor=ink,bookmarksnumbered=true]{hyperref}
\hypersetup{pdftitle={Log-periodic fluctuations in the distribution of integers with prefix-free divisor representations},
 pdfauthor={Xinru Jiang, Jinping Li, Yueming Zhong}}
\newtheorem{theorem}{Theorem}[section]
\newtheorem{lemma}[theorem]{Lemma}
\newtheorem{corollary}[theorem]{Corollary}
\newtheorem{proposition}[theorem]{Proposition}
\numberwithin{equation}{section}
\newcommand{\N}{\mathbb N}
\newcommand{\Z}{\mathbb Z}
\newcommand{\R}{\mathbb R}
\newcommand{\T}{\mathbb T}
\newcommand{\V}{\mathcal V}
\newcommand{\cK}{\mathcal K}

\newcommand{\ba}{\mathbf a}
\newcommand{\ev}{\mathbf e}
\newcommand{\bt}{\boldsymbol\theta}
\newcommand{\bn}{\mathbf n}
\newcommand{\one}{\mathbf 1}
\newcommand{\ones}{\mathbf{1}}
\newcommand{\lb}{\log_b}
\newcommand{\eps}{\varepsilon}
\newcommand{\im}{\mathrm i}
\newcommand{\dd}{\,\mathrm d}
\newcommand{\dT}[1]{\left\|#1\right\|_{\T}}
\newcommand{\jump}[1]{\Delta #1}
\DeclareMathOperator{\rep}{rep}
\DeclareMathOperator{\osc}{osc}
\allowdisplaybreaks[1]
\title{\bfseries\LARGE Log-periodic fluctuations in the distribution of\\[3pt]
 integers with prefix-free divisor representations}
\author{Xinru Jiang\qquad Jinping Li\qquad Yueming Zhong\thanks{Corresponding author.}\\[6pt]
\small Key Laboratory of Engineering Modeling and Statistical Computation of Hainan Province\\
\small School of Mathematics and Statistics, Hainan University, Haikou 570228, P.R. China\\[2pt]
\small\texttt{chiang\_11110@163.com}\quad\texttt{Ljp@hainanu.edu.cn}\quad\texttt{zhongyueming107@gmail.com}}
\date{}
\begin{document}
\maketitle
\vspace{-1.7em}
\begin{abstract}
Fix an integer base $b\ge2$ and a nonempty finite multiset of positive integers with minimum $a$. Among the integers up to $X$ with this multiset of prime exponents, let $R(X)$ be the proportion whose divisors greater than one form a prefix-free set in base $b$. We prove that $R(X)$ converges precisely when all exponents are equal, in which case it tends to one.

If the exponents are not all equal, then $R(X)=G(\log_{b^a}X)+o(1)$, where $G$ is Lipschitz with least positive period one. On each open arc we estimate the number of corners at which the one-sided derivatives differ by more than a given threshold. The locations of all corners in the normalized phase, with the origin fixed, determine $b$, $a$ and the multiset of exponents greater than $a$. This recovery uses neither the directions nor the sizes of the jumps in the derivative. The mean of $G$ then determines the multiplicity of $a$. In particular, $R(X)$ known to within $o(1)$ determines all the parameters in this case.

For $k\ge2$ equal exponents, we obtain a periodic leading coefficient for the exceptional count and locate the points where this coefficient fails to be locally Lipschitz. An error of $o(1/\log\log X)$ in $R(X)$ still allows us to recover all the parameters for these patterns.
\end{abstract}
\noindent{\small\textbf{2020 Mathematics Subject Classification.} Primary 11N25. Secondary 11A63, 11K06.}

\section{Introduction}\label{sec:intro}
In base two the divisors of $125$ greater than one are written $101$, $11001$ and $1111101$. None of these words is a prefix of another. For $15$ the word $11$ representing $3$ is a prefix of $1111$ representing $15$. How often does a prefix occur if we fix the exponents in the prime factorization and let the primes vary?

Let $b\ge2$ be an integer and write $\rep_b(d)$ for the base-$b$ representation of a positive integer $d$ without leading zeros. We call a positive integer $N$ \emph{admissible} if
\[
 \{\rep_b(d):d\mid N,\ d>1\}
\]
is prefix-free. Thus no word in the set can be obtained by appending one or more digits to another. We include $N$ itself when $N>1$ and regard $1$ as admissible. All divisors in the sequel are positive.
For $\ba=(a_1,\ldots,a_s)\in\N^s$, where $\N=\{1,2,\ldots\}$ and $s\ge1$, let
\[
 \mathcal T_{\ba}=\{p_1^{a_1}\cdots p_s^{a_s}:p_1,\ldots,p_s\text{ are distinct primes}\}.
\]
Write $T(X)$ and $F(X)$ for the number of integers in $\mathcal T_{\ba}$ up to $X$ and the number of admissible ones, respectively. Set $R(X)=F(X)/T(X)$ whenever $T(X)>0$. Each integer is counted once, even when some exponents coincide. We identify patterns that differ by a permutation.

Write $a=\min_i a_i$ and let $k$ be its multiplicity. After permuting the entries we have
\begin{equation}\label{pattern}
 \ba=(\underbrace{a,\ldots,a}_{k},c_1,\ldots,c_r),
 \qquad r=s-k,\qquad c_i>a.
\end{equation}
When $r>0$, write $c=\min_i c_i$ and $m=\#\{i:c_i=c\}$. We call such a pattern \emph{mixed}. Unless stated otherwise, $X$ tends to infinity through real values, with $b$ and $\ba$ fixed. Implied constants may depend on these fixed parameters. We use $\log$ for the natural logarithm, with base $e$, and write
\begin{equation}\label{scales}
 Y=X^{1/a},\qquad t=\lb Y,\qquad
 A_j(y)=\frac{y(\log\log y)^{j-1}}{(j-1)!\log y}
 \quad(j\in\N,\ y>e).
\end{equation}

\subsection{From counting to convergence}
The admissible integers in base two form OEIS sequence A090332 \cite{oeis0}. Entries A088862 and A090335 \cite{oeis1,oeis2} ask for the least such integer with a prescribed number of prime factors, counted with and without multiplicity, respectively. The public proof submissions \cite{lts1,lts2} address existence by using prime powers in the first case and squarefree products in the second.

For every base and every fixed exponent pattern, we proved in \cite[Theorem~1.1]{jlz} that $F(X)\asymp T(X)$. These bounds hold even if the first $L$ digits must distinguish all nonunit divisors, for some $L$ depending only on the base and the pattern. They give $\liminf R(X)>0$ but do not decide convergence.

For $r>0$, Naslund's theorem for distinct underlying primes \cite[Theorem~1.1, the formula for $\pi_{\boldsymbol\alpha}$]{naslund} gives an asymptotic formula for $T(X)$. For $r=0$ it suffices to count squarefree products of $k$ primes up to $Y$, as in Landau \cite[p.~37, Eq.~(14)]{landau}. We recover both leading terms below.

Badalov \cite[Theorems~1.1 and~1.2]{badalov} found a continuous log-periodic main term for $R(X)$ when $k=1$. He proved that the proportion fails to converge for $(1,h)$ in base $2^h+1$ when $h\ge8$. The obstacle to a general nonconvergence result is cancellation. In the series for the periodic function, one must allow for jumps of opposite signs at the same point. We bound the total contribution of the terms that could cancel a given family of jumps.

\begin{theorem}\label{th:main}
There is a $1$-periodic Lipschitz function $G\colon\R\to\R$ such that
\begin{equation}\label{mainprofile}
 R(X)=G\big((\lb X)/a\big)+o(1).
\end{equation}
For equal exponents $G\equiv1$. For a mixed pattern,
\[
 0<\min G<\max G<1,
\]
the least positive period of $G$ is $1$, and the set of limit points of $R(X)$ is $[\min G,\max G]$. In this case, for each fixed $\lambda>0$,
\begin{equation}\label{scaling}
 R(\lambda X)-R(X)\longrightarrow0
 \quad\Longleftrightarrow\quad \lambda\in b^{a\Z}.
\end{equation}
Thus $R(X)$ converges exactly when all the exponents are equal.
\end{theorem}

The period in $\lb X$ is therefore $a$ for a mixed pattern. For instance, in base ten with exponents $(2,3)$ the difference $R(100X)-R(X)$ tends to zero, whereas $R(10X)-R(X)$ does not.

\subsection{Counting corners}
Let $\T=\R/\Z$. A \emph{corner} of a real function $f$ on $\T$ is a point $u$ at which the left and right derivatives of the $1$-periodic extension exist, are finite and differ. For an open arc $I\subseteq\T$ and $\eta>0$, put
\[
 N_I(f,\eta)=\#\{u\in I:u\text{ is a corner of }f,\quad |f'_+(u)-f'_-(u)|>\eta\}.
\]

\begin{theorem}\label{th:corners}
Suppose $r>0$. The two one-sided derivatives of $G$ exist everywhere. For every nonempty open arc $I$,
\begin{equation}\label{Gcount}
 N_I(G,\eta)\asymp_{b,\ba,I}
 \frac{\eta^{-a/c}(\log\log(1/\eta))^{m-1}}{\log(1/\eta)}
 \qquad(\eta\downarrow0).
\end{equation}
The lower bound holds even if we count only points where $G'_-(u)-G'_+(u)>\eta$.
\end{theorem}

In particular, the \emph{downward corners}, where $G'_-(u)>G'_+(u)$, are dense. The proof in Section~\ref{sec:inverse} uses their locations together with the period $\log(b^a)$ in $\log X$, the exponent $a/c$ in \eqref{Gcount} and the mean of $G$. We shall also ask what can be recovered from the set of all corners when their directions and sizes are unknown.

\subsection{The exceptions when all exponents coincide}
For $r=0$, write $E(X)=T(X)-F(X)$. When $k=1$, only $O_{a,b}(\log Y)$ primes up to $Y$ yield exceptions \cite[Proposition~2.1, Eq.~(5)]{jlz}. For $k\ge2$ the exceptional count has a different scale. Define
\[
 \mathcal D_a=\{u\in\T:\ell u=0\text{ in }\T
                   \text{ for some }\ell\in\N,\ \ell<a\}.
\]
This is the set of rational points of reduced denominator at most $a-1$, with $0$ assigned denominator $1$. In particular $\mathcal D_1$ is empty.

\begin{theorem}\label{th:except}
Let $\ba=(a,\ldots,a)$ have $k\ge2$ entries. There is a positive continuous function $J$ of least positive period $1$ such that
\begin{equation}\label{excprofile}
 E(X)=A_{k-1}(Y)\big(J(\lb Y)+o(1)\big).
\end{equation}
The function $J$ is locally Lipschitz exactly on $\T\setminus\mathcal D_a$. At each $u_0\in\mathcal D_a$,
\begin{equation}\label{cusp}
 J(u_0+v)-J(u_0)\sim (\log b)\,v\log\log(1/v)
 \qquad(v\downarrow0).
\end{equation}
For every nonempty open arc $I$,
\begin{equation}\label{Jcount}
 N_I(J,\eta)\asymp_{b,a,k,I}\frac{1}{\eta\log(1/\eta)}
 \qquad(\eta\downarrow0).
\end{equation}
\end{theorem}

For $k\ge2$, dividing \eqref{excprofile} by $T(X)\sim A_k(Y)$ gives
\[
 1-R(X)=\frac{(k-1)J(\lb Y)+o(1)}{\log\log Y}.
\]
Fixing the smallest prime factor accounts for the loss of one power of $\log\log Y$. The difficulty is to control the exceptions for which even the smallest prime factor is large.

For example, when $a=3$ the function $J$ fails to be locally Lipschitz only at $0$ and $1/2$ modulo one. Its ordinary corners are nevertheless dense.

\subsection{Recovering the parameters}

Can two different choices of base and exponents give the same proportion up to $o(1)$? Theorem~\ref{th:inverse} rules this out if either pattern is mixed. For equal exponents one must examine the exceptional proportion. At precision $o(1/\log\log X)$ the only remaining ambiguity is between patterns of length one.

For a mixed pattern, suppose we are given only the set
\[
 \mathcal C(G)=\{u\in\T:G'_-(u)\ne G'_+(u)\}
\]
in the phase coordinate of \eqref{mainprofile}. By Theorem~\ref{th:corners}, the closure of this set is the whole circle for every mixed pattern. Which parameters can we recover from the set itself?

\begin{theorem}\label{th:unsigned}
Let $G$ and $\widetilde G$ be the profiles in \eqref{mainprofile} for two mixed patterns in bases $b$ and $b'$, respectively. Use the notation of \eqref{pattern}, with primes for the parameters of the second pattern. If $\mathcal C(G)=\mathcal C(\widetilde G)$ in $\T$, with the same phase origin, then
\[
 b=b',\qquad a=a',\qquad
 \{c_1,\ldots,c_r\}=\{c'_1,\ldots,c'_{r'}\}
 \quad\text{as multisets}.
\]
If, in addition, $\int_{\T}G=\int_{\T}\widetilde G$, then $k=k'$.
\end{theorem}

Here the data give no sign or size at any corner. Neither the period in $\log X$ nor the growth exponent in \eqref{Gcount} is prescribed. The proof in Section~\ref{sec:unsigned} uses the six exponentials theorem to compare two possible scales, then reads off the exponents from prime valuations at suitable corners. Theorem~\ref{th:inverse} has an independent proof.

\subsection{Outline of the proofs}

For a single prime counted up to a cutoff, see Ohkubo and Strauch \cite[Section~2.2]{os} and Badalov \cite[Lemma~3.1]{badalov}. Weighting primes by their reciprocals gives a different law for leading digits \cite[Example~2 with $q=1$]{glunz}. Both types of averaging enter Lemma~\ref{lem:dist}. Pollack and Singha Roy study Dirichlet densities for digit conditions in coprime bases \cite[Theorem~1]{psr} and a prime factor of given rank among unrestricted integers \cite[Theorem~1.1]{large}. Here we give equal weight to squarefree products of a fixed number of primes. The density in the asymptotic formula for their fractional logarithms depends only on the sum of the coordinates and the cutoff.

We first fix the prime powers with exponents greater than $a$. On fixing the sum of the remaining fractional logarithms, we find that only tests with equal exponents on all free primes can produce a jump in the section average. In Sections~\ref{sec:mixed} and~\ref{sec:period} we construct downward jumps and use prime valuations to bound cancellation and exclude shorter periods. For equal exponents we fix the smallest prime instead. Its weight is the reciprocal of that prime, so we must estimate conflicts before summing over primes. Sections~\ref{sec:exception} and~\ref{sec:regularity} carry this out. Section~\ref{sec:bound} gives explicit bounds for $(1,h)$. Sections~\ref{sec:inverse} and~\ref{sec:unsigned} treat the two inverse questions.

\section{Prime factors under a product constraint}\label{sec:dist}
Write $\beta=\log b$ and let $\{x\}$ denote the fractional part of $x$. Identify $\T$ with $[0,1)$ and use normalized Lebesgue measure. The letters $p,q$ and their indexed variants denote primes. All indices of sums and products are integers unless indicated otherwise. Set
\begin{equation}\label{rho}
 \rho(u)=\frac{\beta}{b-1}b^{\{u\}}.
\end{equation}
The density $\rho$ has integral one and lies between $\beta/(b-1)$ and $b\beta/(b-1)$. For $0\le x\le1$, the integral $\int_0^x\rho(u-w)\dd u$ is the distribution function in \cite[Section~2.2]{os} for exponent one and phase $0\le w<1$. The next lemma identifies its role for products of primes.

\begin{lemma}\label{lem:dist}
Fix $j\in\N$ and a finite set of primes to be excluded. Let $Q=q_1\cdots q_j$ range over squarefree products of $j$ primes outside this set, counted without order, and set $\bt=(\theta_1,\ldots,\theta_j)$, where $\theta_i=\{\lb q_i\}$. For every bounded symmetric Riemann integrable function $f$ on $\T^j$,
\begin{equation}\label{distribution}
 \frac{1}{A_j(y)}\sum_{Q\le y}f(\bt)
 =\int_{\T^j}f(\bt)\rho\bigg(\sum_i\theta_i-\lb y\bigg)\dd\bt+o(1)
 \qquad(y\to\infty).
\end{equation}
\end{lemma}

\begin{proof}
We first count ordered tuples of distinct primes, with the prescribed exclusions, and divide by $j!A_j(y)$. This allows us to test individual characters without a symmetry condition. We shall see that only characters depending on the sum of the coordinates contribute to the main term.

Put $M=\log\log y$ and $z=y^{1/(3j)}$. The prime number theorem and partial summation give
\begin{equation}\label{primeharm}
 \sum_{p\le z}\frac1p\sim M,\qquad
 \sum_{z<p\le y}\frac1p\ll_j1,\qquad
 \sum_{p\le z}\frac{\log p}{p}\ll\log y.
\end{equation}
In the middle estimate the integral is bounded by a constant times $\log(\log y/\log z)$.

There are at most $z^j=y^{1/3}$ tuples with all entries at most $z$. If at least two entries exceed $z$, then $j\ge2$. Designate one of these entries and let $D$ be the product of the others. Since $y/D>z$, the designated prime has $O_j(y/(D\log y))$ possible values. A second prime exceeds $z$, so its reciprocal sum is $O_j(1)$ by \eqref{primeharm}. The remaining $j-2$ reciprocal sums give a total of $O_j(yM^{j-2}/\log y)=o(A_j(y))$ for these tuples. It remains to count tuples with exactly one entry above $z$.

Take a character $\exp(2\pi\im\bn\cdot\bt)$ with $\bn\in\Z^j$, and write $\tau_i=2\pi n_i/\beta$. Suppose $q_h$ is the unique large prime, $D=\prod_{i\ne h}q_i$ and $U=y/D\ge y^{2/3}$. For any fixed real $\tau$,
\begin{align}
 \sum_{p\le U}p^{\im\tau}
 &=U^{\im\tau}\pi(U)-\im\tau\int_2^U\pi(v)v^{\im\tau-1}\dd v \notag\\
 &=\frac{U^{1+\im\tau}}{(1+\im\tau)\log U}+o(U/\log U).
 \label{primechar}
\end{align}
In the integral, replacing $\pi(v)$ by $v/\log v$ costs $o(U/\log U)$ by splitting off a fixed initial interval. Integration by parts then gives \eqref{primechar}. For fixed $\tau$, the error is bounded by $\eps(y)U/\log U$ uniformly for $U\ge y^{2/3}$, where $\eps(y)\to0$. Summing over the other entries gives an error $\ll_j\eps(y)yM^{j-1}/\log y$ by \eqref{primeharm}. For large $y$ all excluded primes are below $z$, and removing primes up to $z$ from the inner sum costs $O(z^j)$ in total.

For $j\ge2$ the error $E_1$ in replacing $\log U$ by $\log y$ satisfies
\[
 E_1\ll \frac{y}{\log^2 y}\sum_{q_i\le z,\ i\ne h}\frac{\log D}{D}
 \ll_j \frac{yM^{j-2}}{\log y}.
\]
Indeed, $\log U\ge(2/3)\log y$ and $\log y-\log U=\log D$. Expanding $\log D=\sum_{i\ne h}\log q_i$ leaves one sum of $(\log p)/p$ and $j-2$ sums of $1/p$ in each term, so \eqref{primeharm} gives the second bound. We may now sum over the small primes independently. A repeated pair costs $O_j(M^{j-3})$ in the product of sums when $j\ge3$, since $\sum_p p^{-2}$ is bounded. Allowing a prime from the fixed excluded set costs $O(M^{j-2})$ for $j\ge2$. Thus the contribution with large prime in position $h$ is
\begin{equation}\label{freq}
 \frac{y^{1+\im\tau_h}}{(1+\im\tau_h)\log y}
 \prod_{i\ne h}\sum_{p\le z}p^{-1+\im(\tau_i-\tau_h)}
 +o(A_j(y)).
\end{equation}
For $j=1$ the product is empty and $D=1$.

For fixed $\nu\ne0$ we have $\sum_{p\le z}p^{-1+\im\nu}=o(M)$. To see this, put $r(v)=\pi(v)-v/\log v$. Partial summation gives
\[
 \sum_{p\le z}p^{-1+\im\nu}
 =z^{-1+\im\nu}\pi(z)+(1-\im\nu)\int_2^z\pi(v)v^{-2+\im\nu}\dd v .
\]
The endpoint is $O(1/\log z)$. The contribution of $r(v)$ is $o(\log\log z)$, since $r(v)=o(v/\log v)$. For the remaining integral, the substitution $w=\log v$ gives $\int_{\log2}^{\log z}e^{\im\nu w}\dd w/w$, bounded by integration by parts.

Unless all $n_i$ coincide, every choice of $h$ in \eqref{freq} therefore gives $o(A_j(y))$. If $n_i=n$ for all $i$, summing over $h$ and dividing by $j!A_j(y)=jyM^{j-1}/\log y$ gives
\[
 \frac{\exp(2\pi\im n\lb y)}{1+2\pi\im n/\beta}+o(1).
\]
To evaluate the integral in \eqref{distribution} on the same character, replace $\theta_j$ by $u=\sum_i\theta_i$ modulo one. Integration over the first $j-1$ coordinates gives zero unless $n_i=n_j$ for every $i$. In the remaining case the translated density contributes the factor $e^{2\pi\im n\lb y}$, and
\[
 \int_0^1e^{2\pi\im nu}\rho(u)\dd u
 =\frac{\beta}{b-1}\frac{e^{\beta+2\pi\im n}-1}{\beta+2\pi\im n}
 =\frac{1}{1+2\pi\im n/\beta}.
\]

The zero frequency gives bounded total mass. Uniform approximation by trigonometric polynomials now proves the formula for continuous functions. For a real Riemann integrable function, continuous upper and lower approximations can be chosen with arbitrarily small integral difference. For example, take upper and lower step functions on a fine partition. In thin strips along the faces, interpolate each upper value to $\sup f$ and each lower value to $\inf f$ at the boundary. Boundedness of $\rho$ makes this approximation uniform in the translating phase. Applying this to real and imaginary parts and removing the ordering for symmetric $f$ proves the lemma.
\end{proof}

\section{A formula for the limiting profile}\label{sec:formula}
Let $\V$ be the set of distinct integers $V=\prod_{i=1}^r p_i^{c_i}$ with distinct $p_i$, and take $\V=\{1\}$ if $r=0$. Every $N\in\mathcal T_{\ba}$ with $N\le X$ has a unique decomposition
\begin{equation}\label{decomp}
 N=VQ^a,\qquad V\in\V,\quad Q=q_1\cdots q_k\ \text{squarefree},
 \quad (Q,V)=1,\quad Q\le YV^{-1/a}.
\end{equation}
In particular a repeated exponent contributes no extra multiplicity. When $r>0$ and $\sigma>1/c$,
\begin{equation}\label{convergence}
 \sum_{V\in\V} V^{-\sigma}\le\prod_{i=1}^r\sum_p p^{-\sigma c_i}<\infty.
\end{equation}

\subsection{Prefix conditions for a fixed factor}
Fix an integer $V\ge1$ and let $j\ge1$ be the number of free primes. In Section~\ref{sec:exception} we shall take $V=p^a$ and $j=k-1$. Write
\[
 L(x)=\lb(1+1/x)\quad(x>0),\qquad
 \mathcal E_j=\{0,\ldots,a\}^j\setminus\{\mathbf 0\}.
\]
Write $\one[\cdot]$ for an indicator. If $V$ is not admissible or $b\mid V$, set $H_{V,j}=0$. Otherwise, for $\bt\in\T^j$ put
\begin{equation}\label{fixed}
 H_{V,j}(\bt)=\one\!\left[
  \{\lb(d/h)+\ev\cdot\bt\}\notin[0,L(h))
  \quad\text{for all }h,d\mid V,\ h>1,\ \ev\in\mathcal E_j
 \right].
\end{equation}
Thus $H_{1,j}=1$. This is the several-prime form of the fixed-part condition in \cite[Eq.~(2) and Lemma 2.2]{badalov}. Permuting the coordinates permutes the tests. Their boundaries lie in a finite union of hyperplanes in $[0,1)^j$, so $H_{V,j}$ is Riemann integrable.

\begin{lemma}\label{lem:fixed}
Fix $V\ge1$ and $j\ge1$. Let $Q$ range as in Lemma~\ref{lem:dist}, with a fixed finite exclusion set containing every prime factor of $V$. As $y\to\infty$,
\begin{equation}\label{fixedcount}
 \frac{\#\{Q\le y:VQ^a\text{ is admissible}\}}{A_j(y)}
 =\int_{\T^j} H_{V,j}(\bt)\rho\bigg(\sum_i\theta_i-\lb y\bigg)\dd\bt+o(1).
\end{equation}
\end{lemma}
\begin{proof}
If $V$ contains a conflict then so does $VQ^a$. If $b\mid V$, the divisors $q_1$ and $bq_1$ conflict. Assume neither obstruction occurs. We may first require all $q_i>B$ for any fixed $B>bV$, since adding finitely many exclusions in Lemma~\ref{lem:dist} with $f=1$ changes the count by $o(A_j(y))$.

The nonunit divisors are the fixed $h\mid V$, $h>1$, and the moving divisors $D=d\prod_iq_i^{e_i}$, $d\mid V$, $\ev\in\mathcal E_j$. Each moving divisor has more digits than any fixed divisor. Its representation begins with that of $h$ if and only if $hb^n\le D<(h+1)b^n$ for some integer $n\ge1$. Since $D/h>b$, the condition is equivalent to $\{\lb(D/h)\}<L(h)$, with $n=\lfloor\lb(D/h)\rfloor\ge1$. These are exactly the conflicts excluded by \eqref{fixed}.

It remains to compare two moving divisors. For any positive integers $D,D'$ with $\rep_b(D)$ a proper prefix of $\rep_b(D')$, we have $D b^n\le D'<(D+1)b^n$ for some integer $n\ge1$. In particular
\begin{equation}\label{near}
 \dT{\lb(D'/D)}\le L(D),
\end{equation}
where $\|x\|_{\T}$ denotes distance to the nearest integer. For moving divisors we can bound $L(D)$ by $L(B)$. We use \eqref{near} only as a necessary condition. For equal exponent vectors the left side is the fixed number $\|\lb(d'/d)\|_{\T}$. It cannot be zero for distinct $d,d'$, since then one of the two would be divisible by $b$. These pairs are excluded for large enough $B$.

For unequal vectors, the quantity in \eqref{near} is the distance of $\lb(d'/d)+(\ev'-\ev)\cdot\bt$ to the nearest integer. Since multiplication by a nonzero integer preserves uniform measure on the circle, the set where this distance is at most $L(B)$ has measure at most $2L(B)$. The union over all such pairs is symmetric with boundary of measure zero. By Lemma~\ref{lem:dist} and the boundedness of $\rho$, its normalized count is $O_{V,j,a,b}(L(B))+o(1)$. Applying the lemma also to $H_{V,j}$ shows that the limsup of the absolute difference in \eqref{fixedcount} is $O_{V,j,a,b}(L(B))$ for every sufficiently large fixed $B$. Let $B\to\infty$.
\end{proof}

\subsection{Averaging over a fixed sum}
For $u\in\T$ let $g_{V,j}(u)$ be the average of $H_{V,j}$ on
\begin{equation}\label{section}
 \sum_{i=1}^j\theta_i=u-\frac{\lb V}{a}\pmod1.
\end{equation}
Specifically, integrate over the first $j-1$ coordinates with normalized Lebesgue measure and determine the last by \eqref{section}. When $j=1$ this means evaluation at one point. For $f\in L^1(\T)$, extended to $\R$ with period $1$, put
\begin{equation}\label{kernel}
 (\cK f)(t)=\int_0^1 f(u)\rho(u-t)\dd u
 =\beta e^{-\beta t}\int_{-\infty}^t e^{\beta u}f(u)\dd u.
\end{equation}
For the second equality, write $u=t+w-n$ with $0\le w<1$ and $n=1,2,\ldots$ in the last integral. The sum over $n$ gives $\sum_{n\ge1} b^{-n}=1/(b-1)$, leaving $\int_0^1 f(t+w)\rho(w)\dd w$. In \eqref{fixedcount} take $y=YV^{-1/a}$. On the section \eqref{section} we have $\sum_i\theta_i-\lb y=u-t$ modulo one. Integrating first on this section and then in $u$ gives $(\cK g_{V,j})(t)$.

\begin{proposition}\label{pr:formula}
Set $g_V=g_{V,k}$ and
\begin{equation}\label{sum}
 S=\sum_{V\in\V}V^{-1/a},\qquad H(u)=\sum_{V\in\V}V^{-1/a}g_V(u),\qquad
 G=\cK H/S .
\end{equation}
Then $T(X)\sim SA_k(Y)$ and $F(X)=A_k(Y)((\cK H)(t)+o(1))$. In particular \eqref{mainprofile} holds, and $G=1$ for $r=0$.
\end{proposition}
\begin{proof}
For $r>0$ choose $1/c<\sigma<1/a$. Since $(1+\log V)V^{-1/a}\ll V^{-\sigma}$, \eqref{convergence} gives a summable majorant. For $r=0$ there is only $V=1$. For fixed $V$ the ratio $A_k(YV^{-1/a})/A_k(Y)$ tends to $V^{-1/a}$. To bound the tail independently of $V$, drop the restriction $(Q,V)=1$. Lemma~\ref{lem:dist} with $f=1$ and no excluded primes gives, after enlarging the constant for bounded $y$,
\[
 \#\{Q\le y\}\ll_k y\,\frac{(\log\log(3y))^{k-1}}{\log(3y)}\qquad(y\ge1).
\]
For $y=YV^{-1/a}\ge1$ we have $\log Y/\log(3y)\le 1+\log V/(a\log3)$. Also $\log\log(3y)\le\log\log(3Y)$. After division by $A_k(Y)$ the contribution is therefore bounded by a constant times $(1+\log V)V^{-1/a}$ for large $Y$. This controls the tails of both counts uniformly. Apply Lemma~\ref{lem:fixed} to a finite initial sum and let its cutoff tend to infinity. The unrestricted count follows in the same way with $f=1$.
\end{proof}

For $k=1$ we recover Badalov's formula. Let $E_V=\{u\in[0,1):H_{V,1}(u)=1\}$, $z=\{t-(\lb V)/a\}$ and $\mu(E)=\int_E\beta b^u\dd u$. Splitting the integral at $z$ gives
\[
 (\cK g_{V,1})(t)=b^{-z}\left(\frac{\mu(E_V)}{b-1}+\mu(E_V\cap[0,z))\right).
\]
Consequently $G(t)=\Psi(at)/S$ in the notation of \cite[Theorem 1.1]{badalov}.

\subsection{One-sided derivatives}\label{sec:section}
If $V$ is inadmissible or $b\mid V$, then $g_{V,j}$ vanishes identically. Otherwise, eliminate $\theta_j$ from \eqref{fixed} using \eqref{section}. The linear form in the test becomes
\[
 \lb(d/h)+e_j\left(u-\frac{\lb V}{a}\right)+\sum_{i<j}(e_i-e_j)\theta_i\pmod1 .
\]
If the entries of $\ev$ are not all equal, some $e_i-e_j$ is nonzero. The forbidden set then has section measure $L(h)$ for every $u$. Replacing $u$ by $u+v$ translates the forbidden arc by $-e_jv$, so the symmetric difference has measure at most $2a|v|$. Let $C_{V,j}(u)$ be the fraction of the section passing all these tests. It is Lipschitz by the union bound, and $C_{V,1}=1$.

Write $\ones_j=(1,\ldots,1)\in\Z^j$. For $\ev=\ell\ones_j$ the forbidden condition is
\begin{equation}\label{forbid}
 \left\{\ell\left(u-\frac{\lb V}{a}\right)+\lb(d/h)\right\}<L(h),
 \qquad 1\le\ell\le a,\quad d,h\mid V,\ h>1.
\end{equation}
Thus $g_{V,j}$ equals $C_{V,j}$ outside the union of the half-open arcs in \eqref{forbid} and vanishes on that union. A downward jump can occur only at the start of an arc, and an upward jump only at its end. An endpoint covered by the interior of another arc produces no jump. Each test for a given $\ell$ contributes at most $2\ell$ endpoints. In all cases $g_{V,j}$ has both one-sided limits everywhere and at most $2\tau(V)^2\sum_{\ell=1}^a\ell$ possible jump points, where $\tau$ is the divisor function. For $V\in\V$ we have $\tau(V)=\prod_i(c_i+1)$.

Write $\jump f(u)=f(u+)-f(u-)$ for the jump of $f$ at $u$. The series for $H$ converges uniformly. Its one-sided limits can be taken termwise, and $\sum_V V^{-1/a}|\jump g_V(u)|\le S$ at every $u$. By \eqref{kernel}, $\cK f$ is locally absolutely continuous and $(\cK f)'=\beta(f-\cK f)$ almost everywhere. Integrate this identity over a one-sided interval at $u$ and divide by its length. As the length tends to zero, the average of $f$ tends to the corresponding one-sided limit whenever it exists, while the average of $\cK f$ tends to $(\cK f)(u)$. In particular $G$ is Lipschitz since $0\le H\le S$, and
\begin{equation}\label{corner}
 G'_\pm(u)=\beta\big(H(u\pm)/S-G(u)\big),\qquad
 G'_+(u)-G'_-(u)=\frac{\beta}{S}\jump H(u).
\end{equation}

\section{Counting corners and excluding cancellation}\label{sec:mixed}
Suppose $r>0$ and order the higher exponents so that $c_1=\cdots=c_m=c$ and $c_i>c$ for $i>m$. To obtain the lower bound in Theorem~\ref{th:corners}, we need many downward jumps of $H$ in each open arc. We construct these jumps in individual summands and bound the number that can disappear after summation.

For large $x$ put
\[
 P(x)=x^{1/c}\frac{(\log\log x)^{m-1}}{\log x}.
\]
Applying the unrestricted part of Proposition~\ref{pr:formula} to the vector $(c_1,\ldots,c_r)$ gives
\begin{equation}\label{tailV}
 \#\{V\in\V:V\le x\}\asymp P(x),\qquad
 \sum_{\substack{V\in\V\\V>x}} V^{-1/a}\ll x^{-1/a}P(x).
\end{equation}
The second estimate follows by summing over $2^jx<V\le2^{j+1}x$, since $P(2^{j+1}x)\ll 2^{j/c}(1+j)^{m-1}P(x)$ and $c>a$.

\subsection{Many jumps of a prescribed size}
\begin{lemma}\label{lem:many}
Given a nonempty open arc $I\subset\T$, there are constants $\kappa,\gamma>0$ such that for every sufficiently large $x$ there is a set $\mathcal S_x\subset\V$ of cardinality $\gg_I P(x)$ whose members satisfy
\begin{equation}\label{special}
 \kappa x\le V\le x,\quad (V,b)=1,\quad
 u_V=\{(1+1/a)\lb V\}\in I,\quad \jump g_V(u_V)<-1/2 .
\end{equation}
The points $u_V$ are distinct, and each $V\in\mathcal S_x$ has a prime divisor $p$ with $v_p(V)=c$ and $p^{c+1}\gg x^{1+\gamma}$. We write $v_p$ for the $p$-adic valuation, normalized by $v_p(p)=1$.
\end{lemma}
\begin{proof}
The test $\ell=1$, $d=1$, $h=V$ in \eqref{forbid} starts an arc at $u_V$. We choose the primes in $V$ so that all other tests in \eqref{forbid} are inactive near that point. Choose an open box
$\prod_{i=1}^r(\alpha_i,\alpha_i')\subset(0,a)^r$ and a $\delta>0$ such that throughout the box
\begin{equation}\label{box}
 \left\{(1+1/a)\sum_i c_i x_i\right\}\in I,\qquad
 \dT{\sum_i n_i x_i}>\delta
 \quad(\mathbf 0\ne\bn\in\Z^r,\ |n_i|\le(a+1)c_i).
\end{equation}
The first condition holds on a nonempty open set, since varying $x_1$ alone gives a range of length $(a+1)c_1>1$ before reduction modulo one. The other conditions follow by avoiding finitely many hyperplanes $\sum_i n_i x_i\in\Z$ inside $(0,a)^r$ and taking a sufficiently small box around a remaining point.

Choose $V=\prod_i p_i^{c_i}$ with $\lb p_i\bmod a\in(\alpha_i,\alpha_i')$, taking residues in $[0,a)$. Reduction modulo $a$ preserves both conditions in \eqref{box}, since $(1+1/a)c_i a$ is an integer. The intervals for distinct coordinates are disjoint by the condition on $x_i-x_j$.

Require also $p_i>B>b$. Every $h>1$ dividing $V$ then exceeds $B$, and the number of tests in \eqref{fixed} is bounded in terms of the pattern alone. We may therefore choose $B$ so large that $L(B)<\delta$ and the sum of the forbidden lengths for the nonconstant vectors is less than $1/2$. Logarithms of distinct divisors of $V$ are separated modulo one by more than $\delta$, by \eqref{box} applied to the difference of their exponent vectors. Thus \eqref{near} rules out any conflict in $V$, and the union bound gives $C_{V,k}>1/2$ on every section.

At $u=u_V$ the expression inside the fractional part in \eqref{forbid} is congruent to $\lb(V^\ell d/h)$ modulo one. Its coefficients of $\lb p_i$ are
\[
 \ell c_i+v_{p_i}(d)-v_{p_i}(h)\in[0,(a+1)c_i].
\]
These coefficients vanish simultaneously only for $\ell=1$, $d=1$, $h=V$. In every other case \eqref{box} places the argument more than $\delta$ from an integer, whereas $L(h)<\delta$. Just to the left of $u_V$ all constant-vector tests pass. Just to the right the test with $h=V$, $d=\ell=1$ fails. Thus $g_V(u_V-)>1/2$ and $g_V(u_V+)=0$.

We now count these products. For each $i$ the interval
\[
  (b^{an+\alpha_i},b^{an+\alpha_i'})
\]
contains $\gg b^{an}/n$ primes for all sufficiently large $n$ by the prime number theorem. Its reciprocal prime sum is therefore $\gg1/n$. For $i>m$ fix one such prime $p_i>B$. If $m>1$, choose $p_2,\ldots,p_m$ in their respective intervals, allowing $n$ to vary independently for each $i$ subject to
\[
 B<p_i\le x^\xi,\qquad \xi=\frac{1}{2c(c+1)(m-1)}.
\]
Summing over the complete intervals up to this cutoff gives a reciprocal prime sum $\gg\log\log x$ for each of the $m-1$ positions. For $m=1$ there are no such choices and we set $\xi=0$.

Let $W=\prod_{i>1}p_i^{c_i}$ and $Z=(x/W)^{1/c}$. For $p=p_1$ use the interval above with $n=\lfloor(\lb Z-\alpha_1')/a\rfloor$. It lies in $(b^{-2a}Z,Z]$ and has length $\gg Z$. Since $W\ll x^{1/(2(c+1))}$, with $W$ fixed if $m=1$, $Z$ tends to infinity uniformly in the other choices. The interval provides $\gg Z/\log x$ primes. For each of them
\[
 b^{-2ac}x<V\le x,\qquad
 p^{c+1}\gg (x/W)^{(c+1)/c}\gg x^{1+1/(2c)}.
\]

Thus we may take $\kappa=b^{-2ac}$ and $\gamma=1/(2c)$. Since the intervals distinguish the positions even for repeated exponents, the resulting set $\mathcal S_x$ satisfies
\[
 \#\mathcal S_x\gg \frac{x^{1/c}}{\log x}
       \prod_{i=2}^m\ \sum_{\substack{B<q\le x^\xi\\
                         \lb q\bmod a\in(\alpha_i,\alpha_i')}}\frac1q
 \gg P(x),
\]
where the product is interpreted as $1$ when $m=1$. Finally, $u_V=u_{V'}$ implies $(V/V')^{a+1}=b^{az}$ for some $z\in\Z$. Coprimality to $b$ forces $z=0$, hence $V=V'$.
\end{proof}

\subsection{The cost of an opposing jump}
\begin{lemma}\label{lem:oppose}
If $V,p$ are as in Lemma~\ref{lem:many} and $\jump g_W(u_V)>0$ for $W\in\V$, then $W\gg p^{c+1}$.
\end{lemma}
\begin{proof}
An upward jump requires a forbidden arc for $W$ to end at $u_V$, by Section~\ref{sec:section}. At this endpoint \eqref{forbid} gives
\[
 \ell(u_V-\lb W/a)+\lb d-\lb(h+1)\in\Z .
\]
Substitute $u_V$ from \eqref{special}, multiply by $a$ and exponentiate to get
\begin{equation}\label{rightendpoint}
 V^{(a+1)\ell}=W^\ell\left(\frac{h+1}{d}\right)^a b^{az}
 \qquad(d,h\mid W,\ h>1,\ 1\le\ell\le a,\ z\in\Z).
\end{equation}
Write $e=v_p(W)$. Since $p\nmid b$,
\[
 a v_p(h+1)=(a+1)\ell c-\ell e+a v_p(d).
\]
If $e=0$, then $v_p(h+1)\ge c+c/a>c+1$, so $W\ge h\ge p^{c+1}-1$. If $e=c$, then $p^c\mid h+1$, hence $p\nmid h$ and $W\ge p^c h\ge p^c(p^c-1)$. All remaining values of $e$ are at least $c+1$, since $c$ is the least exponent in $W$.
\end{proof}

\begin{proof}[Proof of Theorem~\ref{th:corners}]
Put $w=S\eta/\beta$, so that \eqref{corner} turns the question into counting jumps of $H$ exceeding $w$ in absolute value. For the upper bound take $x=w^{-a}$. By \eqref{tailV} and the endpoint bound in Section~\ref{sec:section}, the terms with $V\le x$ have $O(P(x))$ possible jump points. In the tail each $g_V$ has boundedly many jumps, all of size at most one. Thus
\[
 \sum_{u\in\T}\left|\sum_{V>x}V^{-1/a}\jump g_V(u)\right|
 \le \sum_{V>x}V^{-1/a}\sum_{u\in\T}|\jump g_V(u)|
 \ll wP(x)
\]
by \eqref{tailV}. Only a countable union of finite sets contributes to these sums. Away from the initial set of endpoints this leaves at most $O(P(x))$ jumps of magnitude greater than $w$.

For the lower bound take $x=(4w)^{-a}$. Each $V\in\mathcal S_x$ contributes a downward jump of magnitude greater than $V^{-1/a}/2\ge2w$ at $u_V$. If $\jump H(u_V)\ge-w$, upward jumps there must contribute at least $w$. Lemma~\ref{lem:oppose} forces every such term to have $W\ge C_0x^{1+\gamma}$ for a fixed $C_0>0$. Since the $u_V$ are distinct, each $W$ occurs at most $2\tau(W)^2\sum_{\ell\le a}\ell$ times with a nonzero jump. With $z_+=\max(z,0)$, interchanging the two nonnegative sums gives
\begin{equation}\label{totalopposition}
 \sum_{V\in\mathcal S_x}\sum_{W\in\V}W^{-1/a}\big(\jump g_W(u_V)\big)_+
 \ll \sum_{\substack{W\in\V\\W\ge C_0x^{1+\gamma}}} W^{-1/a}
 =o(wP(x)).
\end{equation}
The last step uses \eqref{tailV} in the form
\[
 \frac{\sum_{W\in\V,\,W\ge C_0x^{1+\gamma}} W^{-1/a}}{wP(x)}
 \ll\frac{x^{-(1+\gamma)/a}P(x^{1+\gamma})}{x^{-1/a}P(x)}
 \ll x^{-\gamma(1/a-1/c)}=o(1).
\]
At most $o(P(x))$ of the selected points can therefore have $\jump H(u_V)\ge-w$. Since $\#\mathcal S_x\gg_I P(x)$ and $P(x)\to\infty$, at least two distinct points $u_V$ have $\jump H(u_V)<0$ for large $x$. Sections~\ref{sec:period} and~\ref{sec:inverse} each use one such point. Section~\ref{sec:unsigned} uses two. To compare the two cutoffs, write $x=(Cw)^{-a}$, with $C=1$ or $4$. Then $\log x=a\log(1/\eta)+O(1)$ and
\[
 P(x)\sim\frac{1}{a}\left(\frac{\beta}{CS}\right)^{a/c}
 \frac{\eta^{-a/c}(\log\log(1/\eta))^{m-1}}{\log(1/\eta)}.
\]
This proves \eqref{Gcount}, including the assertion about downward jumps.
\end{proof}

\smallskip
\noindent\emph{Opposite jumps at the same point.}
Take $b=2$, $\ba=(1,2)$ and $u=\{\log_2 625\}$. For an odd prime $q$, the factor $V=q^2$ is admissible. Indeed, if $2^m<q<2^{m+1}$, then $q^2\ge(q+1)2^m$. For $h=q^i$ and $d=q^j$ in \eqref{forbid}, put $e=2+i-j$ and multiply $625/q^e$ by the unique power of two that puts it in $[1,2)$. The test forbids the point if the result is less than $1+q^{-i}$.

For $q=5$ the four values, in order of increasing $e$, are $125/64$, $25/16$, $5/4$ and $1$. Only the last test starts an arc at $u$, and the others are inactive. For $q=1249$, the first value is $1250/1249$, the right endpoint for $(i,j)=(1,2)$. The other three values are
\[
 \frac{625\cdot 2^{12}}{1249^2},\qquad
 \frac{625\cdot 2^{22}}{1249^3},\qquad
 \frac{625\cdot 2^{32}}{1249^4},
\]
all in $(21/20,2)$. Hence $\jump g_{25}(u)=-1$ and $\jump g_{1249^2}(u)=1$. Any upward jump from $q^2$ with $q\ne5$ requires $625\mid q^i+1$ by \eqref{rightendpoint}, so $q\ge29$. Even allowing for all such jumps, we get
\[
 \jump H(u)\le -\frac1{25}+\sum_{n\ge29}\frac1{n^2}
 \le -\frac1{25}+\frac1{28}<0.
\]
Thus an opposing jump need not erase the corner.

\section{Convergence and the least period}\label{sec:period}

\begin{proof}[Proof of Theorem~\ref{th:main}]
By Proposition~\ref{pr:formula} and \eqref{corner} it remains to treat $r>0$. Choose a point $u_V$ from Lemma~\ref{lem:many} where $H$ has a strict downward jump, as in the proof of Theorem~\ref{th:corners}. Since $0\le H\le S$, its two distinct one-sided limits show that both $H$ and $S-H$ have positive integral. The strictly positive lower bound for $\rho$ gives $0<\min G\le\max G<1$, and the jump makes the middle inequality strict.

A continuous nonconstant $1$-periodic function cannot have an irrational period because the multiples of such a period are dense modulo one. Suppose $G$ has a period $m_0/n$ with integers $0<m_0<n$. The two one-sided derivatives agree with their respective translates. By \eqref{corner}, $H$ jumps down at $u_V+m_0/n$, so some $g_W$ jumps down there. At this starting endpoint, \eqref{forbid} gives
\[
 \ell\left((1+1/a)\lb V+m_0/n-\lb W/a\right)+\lb(d/h)\in\Z.
\]
Multiplying by $an$ and exponentiating in base $b$ yields
\begin{equation}\label{leftendpoint}
 V^{(a+1)\ell n} b^{a\ell m_0}
 =W^{\ell n}(h/d)^{an}b^{anz}
 \quad(d,h\mid W,\ h>1,\ 1\le\ell\le a,\ z\in\Z).
\end{equation}
For every $p_i\mid V$ put $e_i=v_{p_i}(W)$. Since $p_i\nmid b$, taking valuations gives
\[
 (a+1)\ell c_i=\ell e_i+a\big(v_{p_i}(h)-v_{p_i}(d)\big)\le(\ell+a)e_i.
\]
The ratio $(a+1)\ell/(\ell+a)$ is at least one, with equality only for $\ell=1$. Thus $e_i\ge c_i$, strictly if $\ell>1$. On the other hand $\sum_{p_i\mid V}e_i\le\sum_{p\mid W}v_p(W)=\sum_i c_i$. This forces $\ell=1$ and $e_i=c_i$ for every $i$, leaving no other prime factor of $W$. Hence $W=V$. Equality at every prime then gives $h=V$ and $d=1$. Equation~\eqref{leftendpoint} would imply $m_0/n=z$, a contradiction.

For each $0\le u<1$, take $X=b^{a(j+u)}$ with $j\to\infty$ through the integers. Equation~\eqref{mainprofile} gives the limit $G(u)$, and compactness and continuity give no other limit points. The image of the circle is the full interval between the extreme values. Finally $R(\lambda X)-R(X)=G(t+(\lb\lambda)/a)-G(t)+o(1)$. Testing the same sequences shows that this difference tends to zero exactly when $(\lb\lambda)/a$ is an integer.
\end{proof}

\section{The exceptional count for equal exponents}\label{sec:exception}
Let $\ba=(a,\ldots,a)$ have $k\ge2$ entries. Write $N=Q^a$ with $Q=p_1\cdots p_k\le Y$ and $p_1<\cdots<p_k$. The estimates for $T$ and $F$ in Proposition~\ref{pr:formula} have the same leading term. Subtracting them gives only $E(X)=o(A_k(Y))$. To reach the scale $A_{k-1}(Y)$ we count exceptions directly, grouping them by their smallest prime factor.

\subsection{Fixing the smallest prime}\label{sec:smallest}
We shall prove that the following nonnegative series defines an integrable function $B$ (possibly infinite on a null set), and that its convolution $J$ gives the coefficient in \eqref{excprofile}.
\begin{equation}\label{Bp}
 B_p(u)=1-g_{p^a,k-1}(u),\qquad
 B(u)=\sum_p\frac{B_p(u)}p,\qquad J=\cK B .
\end{equation}
Fix $p_1=p$. Apply Lemmas~\ref{lem:dist} and~\ref{lem:fixed} to the other $k-1$ primes with $V=p^a$, $y=Y/p$ and all primes up to $p$ excluded. Since $A_{k-1}(Y/p)/A_{k-1}(Y)\to1/p$ for fixed $p$, the contribution to $E(X)$ is
\begin{equation}\label{fixedp}
 A_{k-1}(Y)\left(\frac{(\cK B_p)(t)}p+o_p(1)\right).
\end{equation}
The shift $\lb p$ is already included in \eqref{section}. The ratio of the two $A_{k-1}$ terms supplies $1/p$, and no factor $k$ occurs because each product has a unique smallest prime.

Call $p$ exceptional for the fixed part if $b\mid p^a$ or $p^a$ itself is not admissible. The first condition allows only finitely many primes. In the second case
\[
 p^ib^n\le p^j<(p^i+1)b^n
 \quad(1\le i<j\le a,\ n\ge1).
\]
Set $\ell=j-i$. We have $0\le p^\ell-b^n<b^n/p^i\le p^{\ell-1}$, so
\[
 (p-1)^\ell\le p^\ell-p^{\ell-1}<b^n\le p^\ell.
\]
Thus $p=\lceil b^{n/\ell}\rceil$, as in \cite[Eq.~(7)]{jlz}. For the binary case see also \cite{lts1}. For $D\le p<2D$, $D\ge2$, the possible $n$ lie between $\ell\lb(D-1)$ and $\ell\lb(2D)$. This leaves $O_{a,b}(1)$ primes per dyadic block, hence $O_{a,b}(\log Y)$ such primes up to $Y$ and a convergent sum of reciprocals.

For a nonexceptional $p$, each forbidden test in \eqref{fixed} has measure $L(h)\le L(p)$ on the full torus. Since their number is bounded in terms of $a$ and $k$, averaging over all sections yields $\int_\T B_p\ll1/p$. For exceptional $p$ we have $B_p=1$. Tonelli's theorem now gives
\[
 \int_\T B=\sum_p\frac1p\int_\T B_p<\infty ,
\]
although $B$ may be infinite at individual points. The integral is positive, since for every nonexceptional $p$ the test with $h=p$, $d=1$, $\ev=\ones_{k-1}$ excludes a set of positive measure. Thus $\min J>0$ by the lower bound for $\rho$. The series $\sum_p(\cK B_p)/p$ converges uniformly to $J$ because $\|\cK f\|_\infty\le\|\rho\|_\infty\|f\|_1$. By \eqref{kernel}, $J$ is locally absolutely continuous and
\begin{equation}\label{Jder}
 J'=\beta(B-J)\quad\text{almost everywhere}.
\end{equation}

\subsection{Uniform control of the discarded primes}
We need to pass from \eqref{fixedp} to a sum over all $p$. Integrability of the limiting function alone does not justify this step.

\begin{lemma}\label{lem:uniform}
Let $E_{>M}(Y)$ count the $Q\le Y$ with $p_1>M$ for which $Q^a$ is not admissible. For all sufficiently large $M$,
\begin{equation}\label{tailE}
 E_{>M}(Y)\ll_{a,b,k}\sqrt Y+\frac{A_{k-1}(Y)}{M}
\end{equation}
for large $Y$, with a constant independent of $M$.
\end{lemma}
\begin{proof}
Discard $Q\le\sqrt Y$. We then have $p_k>Y^{1/(2k)}$. If two divisors conflict, their exponent vectors differ by a nonzero integer vector $\bn$ with $|n_i|\le a$. The smaller divisor is at least $p_1$, so by \eqref{near}
\begin{equation}\label{nearp}
 \dT{\sum_i n_i\lb p_i}\le L(p_1)\le\frac{1}{p_1\beta}.
\end{equation}
Fix such a vector $\bn$ and let $E_{\bn}$ count the products in the remaining range satisfying \eqref{nearp}. Put $h=\max\{i:n_i\ne0\}$. We choose the last nonzero coefficient so that, if $h<k$, the restriction does not involve the largest prime.

Suppose first that $h>1$. Hold all the other primes fixed and restrict $p_h$ to a dyadic block $[D,2D)$, $D=2^i$, meeting $[p_1,\infty)$. On this block $n_h\lb v$ varies by $O_{a,b}(1)$ and its derivative has magnitude $\gg 1/D$. Thus \eqref{nearp} confines $p_h$ to $O_{a,b}(1)$ intervals of length $O(D/p_1)$. Enclose each in an interval $(A,A+H]$ with integral endpoints, $A\asymp D$ and $1\le H\ll D/p_1$. Rounding costs at most two units, absorbed since $D\ge p_1/2$.

For $M$ large we have $H<A$. Each prime in $(A,A+H]$ divides the numerator of $(A+1)\cdots(A+H)/H!$ and exceeds $H$. Their product therefore divides $\binom{A+H}{H}$. Using $H!\ge(H/e)^H$, we obtain
\[
 \log\binom{A+H}{H}
 \le H\log\!\left(\frac{e(A+H)}{H}\right)
 \ll \frac{D}{p_1}\log(2p_1),
\]
since $s\log(e(A+s)/s)$ is increasing for $s>0$ and we can substitute $s=C D/p_1$ for a sufficiently large fixed $C$. Summing over the intervals and using $\log p_h\ge\log D$, we obtain the following bound for the number $\mathcal N(D)$ of possible values of $p_h$.
\begin{equation}\label{block}
 \mathcal N(D)\ll \frac{D\log(2p_1)}{p_1\log D}.
\end{equation}
If $h=1$, the condition on the block is $\|n_1\lb p_1\|_{\T}\ll1/D$. The derivative bound now leaves only $O(1)$ integers per block.

Write $U=Y/(p_1\cdots p_{k-1})$ and $M_Y=\log\log Y$. We need only consider $U>Y^{1/(2k)}$. If $h=k$, each relevant dyadic block has $D\ge p_1/2$ and $\log D\gg_k\log Y$. Summing \eqref{block} and using $\sum_{D\le U}D\le2U$ over dyadic $D$ bounds the number of choices for $p_k$ by $O(U\log(2p_1)/(p_1\log Y))$. The factor $U$ supplies one more $1/p_1$. Each of the $k-2$ intermediate primes contributes a reciprocal sum $O(M_Y)$, giving
\begin{equation}\label{tailsum}
 E_{\bn}\ll\frac{Y M_Y^{k-2}}{\log Y}
         \sum_{p>M}\frac{\log(2p)}{p^2}
 \ll \frac{A_{k-1}(Y)}M .
\end{equation}
For the last estimate, $\sum_{D<p\le2D}\log(2p)/p^2\ll1/D$ by the prime number theorem. Sum over $D=2^iM$ for $i\ge0$.

If $h<k$, count $p_k$ first, using $\pi(U)\ll_k U/\log Y$. For $1<h<k$ we can now sum over $p_h$ with weight $1/p_h$. By \eqref{block},
\[
 \sum_{p_h\ \mathrm{permitted}}\frac1{p_h}
 \le\sum_{\substack{p_1/2\le D\le Y\\D=2^i}}\frac{\mathcal N(D)}D
 \ll \frac{\log(2p_1)}{p_1}\sum_{1\le i\le\log_2Y}\frac1i
 \ll M_Y\frac{\log(2p_1)}{p_1},
\]
where $D$ runs over powers of two. The other $k-3$ intermediate primes supply $O(M_Y^{k-3})$, giving \eqref{tailsum} again. If $h=1$, the $O(1)$ possible values per block for $p_1>M$ have reciprocal sum $O(1/M)$ in total. There remain $k-2$ unrestricted reciprocal sums. When $k=2$ only the cases $h=1$ and $h=k$ occur. Summing over at most $(2a+1)^k-1$ vectors and restoring the discarded range proves \eqref{tailE}.
\end{proof}

Summing \eqref{fixedp} over $p\le M$ and applying Lemma~\ref{lem:uniform}, we obtain
\[
 \limsup_{Y\to\infty}\left|\frac{E(Y^a)}{A_{k-1}(Y)}-J(\lb Y)\right|
 \le \frac{C}{M}+\left\|\sum_{p>M}\frac{\cK B_p}{p}\right\|_\infty .
\]
The uniform convergence proved above lets us send $M\to\infty$. This proves \eqref{excprofile}.

\section{Singularities and corners of the exceptional profile}\label{sec:regularity}
The weights $1/p$ in \eqref{Bp} are not summable. To locate the singularities of $J$ we separate the forbidden arcs whose left endpoints do not depend on $p$.

\subsection{Intervals with a common starting point}
For $V=p^a$, use $h=p^i$, $d=p^j$ in \eqref{forbid}. Its conditions are
\begin{equation}\label{pinterval}
 \big\{\ell u+(j-i-\ell)\lb p\big\}<L(p^i),
 \qquad 1\le i\le a,\quad 0\le j\le a,\quad 1\le\ell\le a.
\end{equation}
Each condition in \eqref{pinterval} forces $B_p(u)=1$, including when $B_p$ is identically one. If $j-i-\ell=0$, then $\ell<a$. For a fixed such $\ell$, all the corresponding tests have the same starting points. The largest forbidden set occurs at $i=1$, $j=1+\ell$. Their union over $\ell$ has indicator
\begin{equation}\label{Dp}
 D_p(u)=\one\big[\{\ell u\}<L(p)\ \text{for some }1\le\ell<a\big].
\end{equation}
Thus $0\le D_p\le B_p$ everywhere, and $D_p=0$ for $a=1$. For $u\in\mathcal D_a$ we have $D_p(u)=1$ for every prime $p$, so $B(u)=+\infty$. In the next estimate we take the difference before summing over $p$.

\begin{lemma}\label{lem:bounded}
Uniformly in $u\in\T$ and $P\ge2$,
\begin{equation}\label{regtail}
 0\le\sum_{p\ge P}\frac{B_p(u)-D_p(u)}p\ll_{a,b,k}\frac1P.
\end{equation}
\end{lemma}
\begin{proof}
Fix $u$ and consider $D\le p<2D$. The exceptional primes from Section~\ref{sec:smallest} contribute $O(1/D)$. For the others, consider first a test in \eqref{pinterval} with $w=j-i-\ell\ne0$. The function $v\mapsto\ell u+w\lb v$ varies by a bounded amount on the block, with derivative of magnitude $\gg1/D$. The test requires its value to be within $O(1/D)$ of an integer. Only $O(1)$ integers are relevant, and each gives an interval of length $O(1)$ for $v$. This accounts for a further $O(1/D)$ after weighting.

All other contributions to $B_p-D_p$ come from nonconstant exponent vectors. Their combined section measure is $O(1/p)$ by Section~\ref{sec:section}. Thus they contribute $O(\sum_{D\le p<2D}p^{-2})=O(1/D)$ on the block. All bounds are uniform in $u$. Summing over $D=2^iP$ for $i\ge0$ proves \eqref{regtail}.
\end{proof}

On a compact subarc disjoint from $\mathcal D_a$, the distances $\|\ell u\|_\T$ for $1\le\ell<a$ are bounded away from zero. Hence $D_p=0$ there for all sufficiently large $p$. By \eqref{regtail} the series defining $B$ converges uniformly on each such subarc. The partial sums are locally bounded and have one-sided limits, so $B$ has these properties as well. Equation~\eqref{Jder} gives local Lipschitz continuity of $J$. At such points
\begin{equation}\label{jumpB}
 J'_+(u)-J'_-(u)=\beta\jump B(u).
\end{equation}

\subsection{The dependence on the reduced denominator}
Let $u_0\in\mathcal D_a$ have reduced denominator $d$, and put $U(v)=(b^v-1)^{-1}$. Take $v>0$ so small that $av<1/(2d)$ and $U(dv)\ge2$. If $p<U(dv)$, then $dv<L(p)$ and $\ell=d$ in \eqref{Dp} forces $B_p(u_0+v)=1$. If $p\ge U(dv)$, then $L(p)\le dv$. For $d\mid\ell$ the fractional part is $\ell v\ge dv$. For $d\nmid\ell$, we have $1/d\le\{\ell u_0\}\le1-1/d$. Adding $\ell v<1/(2d)$ cannot take this fractional part past one, and the new value exceeds $dv$. Thus $D_p(u_0+v)=0$ for every $p\ge U(dv)$, including equality. Since $1/U(dv)=O(v)$, \eqref{regtail} gives
\begin{equation}\label{local}
 B(u_0+v)=\sum_{p<U(dv)}\frac1p+O(v).
\end{equation}
As $U(dv)\sim1/(d\beta v)$, the prime number theorem and partial summation give $B(u_0+v)\sim\log\log(1/v)$. Absolute continuity and \eqref{Jder} imply
\[
 J(u_0+v)-J(u_0)=\beta\int_0^v\big(B(u_0+w)-J(u_0+w)\big)\dd w .
\]
The $J$ term is $O(v)$ after integration, whereas $\int_0^v\log\log(1/w)\dd w\sim v\log\log(1/v)$ by l'H\^opital's rule. This proves \eqref{cusp} and excludes local Lipschitz continuity at $u_0$.

The left derivative is finite. Take $0<w<1/(2ad)$ and $1\le\ell<a$. If $d\mid\ell$, then $\{\ell(u_0-w)\}=1-\ell w$. Otherwise $\{\ell u_0\}\ge1/d$. In either case $\{\ell(u_0-w)\}\ge1/(2d)$. Thus $D_p$ vanishes throughout this left neighbourhood for all sufficiently large $p$. By \eqref{regtail} the series for $B$ converges uniformly there, so $B(u_0-)$ exists and $J'_-(u_0)=\beta(B(u_0-)-J(u_0))$.

The leading term in \eqref{cusp} is independent of $d$. The next estimate detects the denominator. Write $M_{\rm pr}$ for the constant in the reciprocal prime sum, and put $L_v=\log(1/v)$.

\begin{proposition}\label{pr:refined}
Let $u_0\in\mathcal D_a$ have reduced denominator $d$. As $v\downarrow0$,
\begin{equation}\label{expansion}
 \frac{J(u_0+v)-J(u_0)}{\beta v}
 =\log L_v+M_{\rm pr}-J(u_0)
   +\frac{1-\log(d\beta)}{L_v}+o(1/L_v).
\end{equation}
\end{proposition}
\begin{proof}
We need the reciprocal prime sum with an error $o(1/\log x)$. This follows from the ordinary prime number theorem. Write $\Lambda(p^j)=\log p$ for $j\ge1$ and $\Lambda(n)=0$ otherwise. Since $\sum_{n\le x}\Lambda(n)\sim x$, we have
\[
 \frac1x\sum_{n\le x}\Lambda(n)\{x/n\}
   \longrightarrow\int_0^1\{1/t\}\dd t .
\]
For interval indicators in the variable $n/x$ this follows directly from the prime number theorem. Step functions then give the result for the bounded Riemann integrable function $\{1/t\}$, with value zero assigned at $t=0$. Its only possible discontinuities are $0$ and the reciprocals of positive integers. The identity $\sum_{d\mid n}\Lambda(d)=\log n$ gives
\[
 \sum_{n\le x}\log n=\sum_{d\le x}\Lambda(d)\lfloor x/d\rfloor.
\]
Dividing by $x$ and using Stirling's formula on the left, we find
\[
 \sum_{d\le x}\frac{\Lambda(d)}d=\log x-1+
       \frac1x\sum_{d\le x}\Lambda(d)\{x/d\}+o(1).
\]
The contribution from prime powers of exponent at least two tends to $\sum_p\log p/(p(p-1))<\infty$. Thus $A(x)=\sum_{p\le x}(\log p)/p=\log x+C'+e(x)$ with $e(x)\to0$. Partial summation gives
\[
 \sum_{p\le x}\frac1p=\frac{A(x)}{\log x}+\int_2^x\frac{A(t)}{t\log^2t}\dd t .
\]
The terms $C'/\log x$ cancel. After extracting the constant from the integral of the error, the remainder is
\[
 \frac{e(x)}{\log x}-\int_x^\infty\frac{e(t)}{t\log^2 t}\dd t=o(1/\log x).
\]
Its absolute value is at most $2\sup_{t\ge x}|e(t)|/\log x$. Absorbing the constant terms into $M_{\rm pr}$, and changing the endpoint at cost $O(1/x)$, yields
\[
 \sum_{p<x}\frac1p=\log\log x+M_{\rm pr}+o(1/\log x).
\]

Now $\log U(dv)=L_v-\log(d\beta)+O(v)$. Substitution in \eqref{local} gives
\[
 B(u_0+v)=\log L_v+M_{\rm pr}-\frac{\log(d\beta)}{L_v}+o(1/L_v).
\]
For sufficiently small $w>0$, the derivative of $w\log L_w$ is $\log L_w-1/L_w>0$. Hence \eqref{cusp} gives
\[
 \sup_{0<w\le v}|J(u_0+w)-J(u_0)|\ll v\log L_v=o(1/L_v).
\]
We may therefore use $J(u_0)$ in the average of \eqref{Jder} over $0<w<v$. The average of the $o(1/L_w)$ remainder is $o(1/L_v)$ since $L_w\ge L_v$ for $0<w\le v$. For the other terms,
\[
 \frac1v\int_0^v \log L_w\dd w
 =\log L_v+\frac1v\int_0^v\frac{\dd w}{L_w}
 =\log L_v+\frac1{L_v}+O(L_v^{-2}).
\]
Integration by parts gives the first equality. For the second, $\int_0^v\dd w/L_w=v/L_v-\int_0^v\dd w/L_w^2$, with the last integral at most $v/L_v^2$. This supplies the $1$ in the numerator in \eqref{expansion}.
\end{proof}

\subsection{The number of ordinary corners}
At a fixed point outside $\mathcal D_a$ we claim that
\[
 \sum_{q\ge P}\frac{|\jump B_q(u)|}{q}\ll_{a,b,k}\frac1P
 \qquad(u\notin\mathcal D_a,\ P\ge2).
\]
A left endpoint of an arc defining $D_q$ lies in $\mathcal D_a$. A jump of $D_q$ elsewhere must therefore occur at a right endpoint $\{\ell u\}=L(q)$ with $1\le\ell<a$. For each $\ell$ the strict decrease of $L$ leaves at most one possible $q$. Writing $Z_q=B_q-D_q\ge0$, we obtain
\[
 \sum_{q\ge P}\frac{|\jump B_q(u)|}{q}
 \le \frac{a-1}{P}+\sum_{q\ge P}\frac{Z_q(u+)+Z_q(u-)}{q}.
\]
Each one-sided sum is $O(1/P)$ by the uniform convergence in \eqref{regtail}. Bounding the absolute values before summing will allow us to retain only the jumps opposing a given one.

Take $P=C/\eta$ for a sufficiently large constant $C$. By \eqref{jumpB} any corner of size greater than $\eta$ must occur at a jump of some $B_q$ with $q<P$. Each $B_q$ has at most $2(a+1)^2\sum_{\ell\le a}\ell$ possible jump points by Section~\ref{sec:section}. This gives the upper bound $O(\pi(P))$, since points of $\mathcal D_a$ have infinite right slope and are excluded.

For the lower bound take an open arc $I_0$ whose closure lies in $I\setminus\mathcal D_a$. Choose an interval $(\alpha,\alpha')\subset(0,1)$ and $\delta>0$ such that for every $x$ in this interval
\[
 \{(a+1)x\}\in I_0,\qquad
 \|nx\|_{\T}>\delta\quad(1\le n\le a(a+1)).
\]
As in \eqref{box}, remove the finitely many resonant points from the preimage of $I_0$ and shrink the interval. Take large primes $p$ with $\{\lb p\}\in(\alpha,\alpha')$. Then $p\nmid b$, and \eqref{near} excludes conflicts among $p,\ldots,p^a$ since $L(p)<\delta$. At $u_p=\{(a+1)\lb p\}$ the coefficient of $\lb p$ in \eqref{pinterval} is
\[
 a\ell+j-i\in[0,a(a+1)-1].
\]
It vanishes only for $\ell=1$, $i=a$, $j=0$. This test begins a forbidden arc at $u_p$, while the other tests in \eqref{pinterval} are inactive in a neighbourhood. The nonconstant vectors exclude a fraction $O(1/p)$ of each section. Consequently $B_p(u_p-)=O(1/p)$ and $B_p(u_p+)=1$, so $\jump B_p(u_p)\ge1/2$ for large $p$.

A downward jump of $B_q$ at $u_p$ for $q\ne p$ requires an arc for $q$ to end there. At a right endpoint of \eqref{pinterval},
\[
 (a+1)\ell\lb p+(j-i-\ell)\lb q
       \equiv\lb(q^i+1)-i\lb q\pmod1 .
\]
Thus $p^{(a+1)\ell}=q^{\ell-j}(q^i+1)b^z$ for some $z\in\Z$. Since $p\nmid bq$, taking $p$-adic valuations gives $p^{(a+1)\ell}\mid q^i+1$, so $q^i\ge p^{(a+1)\ell}-1$. Since $i\le a$ and $\ell\ge1$, we have $q\gg p^{1+1/a}$. The absolute jump estimate above yields
\[
 \jump B(u_p)\ge\frac1{2p}-O(p^{-1-1/a})\ge\frac1{3p}
\]
for all sufficiently large $p$. These points are distinct, since $p\nmid b$ and distinct primes cannot have a ratio whose $(a+1)$st power is a power of $b$. As in Lemma~\ref{lem:many}, take a window $(b^{n+\alpha},b^{n+\alpha'})$ below $\beta/(4\eta)$ with both endpoints comparable to $1/\eta$. The prime number theorem gives $\gg_I1/(\eta\log(1/\eta))$ primes in this window. Each gives a corner of size at least $\beta/(3p)>\eta$ by \eqref{jumpB}.

\begin{proof}[Completion of the proof of Theorem~\ref{th:except}]
Only the least period of $J$ remains to be determined. At the point $u_p$ just constructed we have $J'_+(u_p)>J'_-(u_p)$, so $J$ is nonconstant. An irrational period is impossible by continuity. Suppose $m_0/n$ is a period with integers $0<m_0<n$. Then $u_p+m_0/n$ is again an ordinary corner of the same sign and lies outside $\mathcal D_a$. By local uniform convergence and \eqref{jumpB}, at least one $B_q$ jumps up there. Such a jump must occur at the start of an arc in \eqref{pinterval}, so
\[
 \ell\big((a+1)\lb p+m_0/n\big)+(j-i-\ell)\lb q\in\Z .
\]
Multiplying by $n$ and exponentiating gives
\[
 p^{(a+1)\ell n}q^{(j-i-\ell)n}=b^{nz-\ell m_0}
 \qquad(z\in\Z).
\]
Since $p\nmid b$, the $p$-adic valuation forces $q=p$ and $a\ell+j-i=0$. Hence $\ell=1$, $i=a$ and $j=0$. We obtain $nz=m_0$, contradicting $0<m_0<n$.
\end{proof}

The two corner counts yield different thresholds for summability. In the case of $J$ the sum below excludes the points with infinite right derivative.

\begin{corollary}\label{cor:powers}
Let $f=G$ for a mixed pattern or $f=J$ for a pattern of $k\ge2$ equal exponents. For every nonempty open arc $I$ and every $z>0$,
\[
 \sum_{\substack{u\in I\\u\ {\rm a\ corner\ of}\ f}}
      |f'_+(u)-f'_-(u)|^z<\infty
 \quad\Longleftrightarrow\quad
 \begin{cases}
 z>a/c &\text{if } f=G,\ r>0,\\
 z>1   &\text{if } f=J,\ r=0,\ k\ge2 .
 \end{cases}
\]
\end{corollary}
\begin{proof}
Each count is finite at every positive threshold, so the set of corners is countable. For each jump of magnitude $d$, write $d^z=z\int_0^d\eta^{z-1}\dd\eta$. By Tonelli's theorem the sum is
\[
 z\int_0^\infty\eta^{z-1}N_I(f,\eta)\dd\eta .
\]
Only the lower endpoint matters, since there are finitely many jumps exceeding one. Substituting \eqref{Gcount} and \eqref{Jcount} gives the thresholds above. At either critical exponent the integrand dominates a positive multiple of $1/(\eta\log(1/\eta))$ near zero, so the integral diverges.
\end{proof}

\section{An explicit lower bound for the oscillation}\label{sec:bound}
For $(1,h)$ in base $2^h+1$, Badalov \cite[Lemma~5.1]{badalov} used the fixed prime $q=2$ and the mantissa intervals $[3/2,2)$ and $[2,3)$. Comparing the admissible fractions on adjacent intervals gives a bound for every $b>2^h$. When $h=2$ we also use $q=3$.

\begin{proposition}\label{pr:bound}
Let $\ba=(1,h)$, $h\ge2$, and $b>2^h$. Then
\[
 \osc R:=\limsup_{X\to\infty} R(X)-\liminf_{X\to\infty} R(X)>\frac1{30}.
\]
For $h\ge8$ we have $\osc R>2/13$. For $h=8$ and $b=257$ we have $\osc R>259/1677$.
\end{proposition}
\begin{proof}
Write $N=pq^h$ with distinct primes $p,q$. Set $D=2^h$ and $Z=Db^n$, and let $n$ tend to infinity through the positive integers. Put
\[
 u_h=\sum_{q\ge3}(2/q)^h,\qquad
 \lambda=\frac1{1+u_h},\qquad S_h=\sum_q q^{-h}.
\]
For fixed $0<\alpha<\alpha'$, Proposition~\ref{pr:formula} gives $(\alpha'-\alpha)S_h Z/\log Z$ as the leading term of the unrestricted count in $[\alpha Z,\alpha' Z)$. For a fixed $q$, the prime number theorem gives $(\alpha'-\alpha)q^{-h}Z/\log Z$, since the exclusion $p=q$ costs at most one. The limiting share of $q=2$ is therefore $2^{-h}/S_h=\lambda$.

Take $C=3$ or, when $D<b\le3D/2$, allow also $C=3b/D$. Consider
\[
 I=[3Z/2,2Z),\qquad K=[2Z,CZ).
\]
For $q=2$ put $x=p/b^n=N/Z$. The fixed divisors $2,4,\ldots,D$ are distinct single digits. The other divisors are $2^ip$, $0\le i\le h$. For any two of the latter, the larger divided by the smaller is at most $D<b$. A proper prefix would require a ratio of at least $b$.

For $N\in I$ the leading digit of $p$ is $1$. For $1\le i<h$ the inequalities
\[
 2^i+1\le 2^ix<2^{i+1}\le D
\]
place the leading digit of $2^ip$ strictly between consecutive powers of two. If $Dx<b$, the leading digit of $Dp$ is $\lfloor Dx\rfloor>D$. Otherwise $1\le Dx/b<2$ and the leading digit is $1$. Thus every member of the $q=2$ group in $I$ is admissible.

In $K$, if $2\le x<3$ then $p$ begins with $2$. If $C>3$ and $3\le x<C$, then $2\le Dx/b<3$ since $b\le3D/2$, so $Dp$ begins with $2$. In either case a conflict occurs.

Let $r_I,r_K$ be the admissible fractions in the two intervals. The $q=2$ group alone gives $r_I\ge\lambda+o(1)$ and $r_K\le 1-\lambda+o(1)$. Subtracting the cumulative counts at the endpoints gives
\begin{align*}
 r_I&=4R(2Z)-3R(3Z/2)+o(1),\\
 r_K&=\frac{CR(CZ)-2R(2Z)}{C-2}+o(1).
\end{align*}
Including or excluding the endpoints affects only $O(1)$ integers. The coefficient of $R(2Z)$ in $r_I-r_K$ is $4+2/(C-2)=3+C/(C-2)$. The last two summands are the absolute values of the negative coefficients. Hence
\[
 2\lambda-1\le\liminf_{n\to\infty}(r_I-r_K)
 \le\limsup_{n\to\infty}(r_I-r_K)
 \le\left(4+\frac{2}{C-2}\right)\osc R .
\]
Substitution of $\lambda$ gives
\begin{equation}\label{explicit}
 \osc R\ \ge\ \frac{1-u_h}{1+u_h}\frac{C-2}{4(C-3/2)}.
\end{equation}
For $C=3$ the last factor is $1/6$. Summing over odd integers after the term $q=3$ and using $4/(2j+1)^2<1/(j(j+1))$ gives
\[
 u_h<(2/3)^h+\tfrac12(2/5)^{h-2}.
\]
In particular $u_h<1/2$ for $h\ge3$, which gives $\osc R>1/18$.

For $h=2$ take $C=3$. In $K$ the group $q=3$ has $8/9\le p/b^n<4/3$. For $1\le p/b^n<4/3$ the leading digit of $3p$ is $3$ since $3\le 3p/b^n<4<b$, and $3$ itself is a divisor. This subinterval accounts for a fraction $(4/3-1)/(4/3-8/9)+o(1)=3/4+o(1)$ of that group by the prime number theorem. The $q=3$ group has limiting share $(2/3)^2\lambda$, so this lowers the bound on $r_K$ by $\lambda/3+o(1)$. Using $u_2<17/18$ we obtain
\[
 \osc R\ge\frac{4/3-u_2}{6(1+u_2)}>\frac1{30}.
\]

Finally, for $h\ge8$, comparison with a decreasing integral gives
\[
 u_h\le (2/3)^8+(2/5)^8+\int_0^\infty\left(\frac2{5+2v}\right)^8\dd v
 =(2/3)^8+\frac{19}{14}(2/5)^8<\frac1{25}.
\]
Thus \eqref{explicit} with $C=3$ gives $\osc R>2/13$. At $b=D+1$ the choice $C=3b/D$ improves that bound by the factor $(D+3)/(D+2)$. Taking $D=256$ proves the last assertion.
\end{proof}

For comparison, the lower bound for the oscillation of the proportion in \cite[Theorem 1.2]{badalov} at $(h,b)=(8,257)$ is $5069/193948$. The interval argument also covers $2\le h\le7$ in the family $b=2^h+1$.

\section{Recovery from the asymptotic proportion}\label{sec:inverse}

Write $R_{b,\ba}$ for the proportion in Section~\ref{sec:intro}. We now compare two such functions, allowing both the base and the exponent pattern to vary. As before, equality of patterns means equality as multisets.

\begin{theorem}\label{th:inverse}
Let $b,b'\ge2$ be integers, and let $\ba,\ba'$ be nonempty finite patterns of positive integers.
If at least one pattern is mixed, then
\[
 R_{b,\ba}(X)-R_{b',\ba'}(X)=o(1)
 \quad\Longleftrightarrow\quad (b,\ba)=(b',\ba').
\]
For arbitrary patterns,
\[
 R_{b,\ba}(X)-R_{b',\ba'}(X)=o\!\left(\frac{1}{\log\log X}\right)
\]
holds if and only if the two pairs are identical or both patterns have length one.
\end{theorem}

\begin{proof}
Both parts use the following observation. Suppose
\[
 A(X)=f(\log_D X)+o(1),
\]
where $D>1$ and $f$ is continuous with least positive period $1$. For fixed $\lambda>1$ and $0\le u<1$,
\[
 \lim_{j\to\infty}\big(A(\lambda D^{j+u})-A(D^{j+u})\big)
 = f(u+\log_D\lambda)-f(u)
 \qquad (j\in\N).
\]
Thus $A(\lambda X)-A(X)\to0$ precisely when $\log_D\lambda$ is an integer. Equivalently, the leading term has least period $\log D$ as a function of $\log X$. The least such $\lambda>1$ is $D$, and $f(u)=\lim_{j\to\infty}A(D^{j+u})$. Both $D$ and $f$ are unchanged if we add $o(1)$ to $A$.

\smallskip
\noindent\emph{Mixed patterns.}
If one pattern is mixed and the two proportions differ by $o(1)$, Theorem~\ref{th:main} forces the other pattern to be mixed as well. Applying the observation to $A=R$ gives $D=b^a$ and the normalized profile $G$. This limit recovers $G$ pointwise, so we may compare its one-sided derivatives without differentiating any error term. The value of $D$ alone need not determine $b$ and $a$ separately. We first extract the higher exponents, up to a common factor, from the downward corners of $G$.

Let $\Omega(n)$ count prime factors with multiplicity. For $n>1$ put $\xi_n=\{\log_D n\}$ and define
\[
 \mathcal A=\{n\in\N:n>1,\ (n,D)=1,\ G'_-(\xi_n)>G'_+(\xi_n)\}.
\]
The restriction $(n,D)=1$ prevents a simple ambiguity. The integers $nD^j$ with $j\ge0$ all give the same point, but $\Omega(nD^j)=\Omega(n)+j\Omega(D)$ is unbounded.

For $n\in\mathcal A$, \eqref{corner} gives $\jump H(\xi_n)<0$. Since the jumps add term by term, some $g_W$ jumps down there. By Section~\ref{sec:section} a forbidden arc must start at $\xi_n$. Substituting $\log_D n=(\lb n)/a$ into \eqref{forbid} gives
\[
 \frac{\ell}{a}(\lb n-\lb W)+\lb(d/h)\in\Z ,
 \qquad d,h\mid W,\quad h>1,\quad 1\le\ell\le a .
\]
Equivalently, $n^\ell=W^\ell(h/d)^aD^z$ for some $z\in\Z$. For each $p\mid n$ we have $p\nmid D$, so
\[
 \ell v_p(n)=\ell v_p(W)+a\big(v_p(h)-v_p(d)\big)
 \le(\ell+a)v_p(W)\le\ell(a+1)v_p(W).
\]
It follows that $n\mid W^{a+1}$, even if $W$ and $D$ have a common factor. In particular
\[
 \Omega(n)\le(a+1)\sum_{i=1}^r c_i .
\]

To attain this bound we need a jump that survives summation. The proof of Theorem~\ref{th:corners}, specifically \eqref{special} and \eqref{totalopposition}, supplies a $V$ coprime to $b$ with $\jump H(u_V)<0$. Since
\[
 \xi_{V^{a+1}}=\{(a+1)\log_D V\}=\{(1+1/a)\lb V\}=u_V,
\]
we have $V^{a+1}\in\mathcal A$. The upper bound is attained since $\Omega(V^{a+1})=(a+1)\sum_i c_i$. Conversely, any maximizer $n$ divides some $W^{a+1}$ and has the same $\Omega$ as $W^{a+1}$. A proper divisor would have smaller $\Omega$, hence $n=W^{a+1}$. Factoring any maximizer therefore gives the multiset
\[
 \big\{(a+1)c_1,\ldots,(a+1)c_r\big\}
\]
with all repetitions retained.

Let $s_0=(a+1)c$ be its smallest entry. For any nonempty open arc $I$, taking logarithms in \eqref{Gcount} gives
\[
 \alpha=\lim_{\eta\downarrow0}\frac{\log N_I(G,\eta)}{\log(1/\eta)}=\frac ac .
\]
Thus $s_0\alpha=a(a+1)$ determines the positive integer $a$. We obtain $b=D^{1/a}$ and divide the recovered exponents by $a+1$ to find the $c_i$.

It remains to recover the multiplicity $k$ of $a$. Keep $b,a$ and all $c_i$ fixed, so that $\V$ and $S$ are fixed, and denote the profile by $G_k$. We compare means to remove the constraint on the sum of the coordinates. Integration in $u$ in \eqref{section} restores the full torus measure. Also $\int_\T\cK f=\int_\T f$ by Fubini's theorem and $\int_\T\rho=1$. Hence
\[
 \int_\T G_k=\frac1S\sum_{V\in\V}V^{-1/a}\int_{\T^k}H_{V,k}.
\]
Each test for $H_{V,k}$ remains a test for $H_{V,k+1}$ upon appending a zero to $\ev$. Since $V>1$, we may also take $h=V$, $d=1$ and $\ev=(0,\ldots,0,1)$. This test excludes an arc of length $L(V)$ in the new coordinate alone. Integrating in that coordinate first gives
\[
 \int_{\T^{k+1}}H_{V,k+1}\le(1-L(V))\int_{\T^k}H_{V,k}.
\]
The inequality is automatic if $V$ is inadmissible or $b\mid V$. Since $\int_\T G_k>0$, at least one term on the right in the formula for the mean has positive integral. The mean therefore decreases strictly with $k$. This proves the first assertion, and also the mixed case of the second since $o(1/\log\log X)$ implies $o(1)$.

\smallskip
\noindent\emph{Equal exponents.}
Suppose now that each pattern consists of equal exponents. For a pattern of $k$ copies of $a$, put $D=b^a$ and
\[
 U(X)=(\log\log X)(1-R(X)).
\]
The error condition in the second assertion is equivalent to the two functions $U$ differing by $o(1)$. For $k=1$, the dyadic estimate in Section~\ref{sec:smallest} gives $O_{a,b}(\log Y)$ exceptional primes. Since $T(X)=\pi(Y)$, the prime number theorem gives $U(X)\to0$.

For $k\ge2$ write $J_k$ for the profile in Theorem~\ref{th:except}. Since $A_{k-1}(Y)/A_k(Y)=(k-1)/\log\log Y$ and $\log\log Y=\log\log X-\log a$, we have
\[
 U(X)=(k-1)J_k(\log_D X)+o(1).
\]
The positive minimum of $J_k$ distinguishes this case from $k=1$. Applying the opening observation to $A=U$ determines $D$ and $(k-1)J_k$. Multiplication by a positive constant does not change the set where local Lipschitz continuity fails. This set is $\mathcal D_a$, which determines $a$ because $\mathcal D_1=\varnothing$ and each passage from $a$ to $a+1$ adds the points of reduced denominator $a$. We then know $b$.

Finally, for fixed $a,b$, Tonelli's theorem and \eqref{Bp} give
\[
 \int_\T J_k
 =\sum_p\frac1p\int_{\T^{k-1}}\big(1-H_{p^a,k-1}\big).
\]
Appending a zero to each old test shows that each integral on the right is nondecreasing in $k$. Since $\int_\T J_k>0$, the mean of $(k-1)J_k$ is strictly increasing for $k\ge2$. This determines $k$. Identical pairs give identical proportions, and for two patterns of length one both functions $U$ tend to zero. This proves the converse.
\end{proof}

\smallskip
\noindent\emph{Why the maximization uses downward corners.}
Take $b=3$ and $\ba=(1,2)$. The bound on $\Omega(n)$ in the proof is $4$. Yet $n=2450=2\cdot5^2\cdot7^2$ is coprime to $3$ and gives an upward corner of $G$ at $\xi_n$. Indeed, take $V=49$. Its nonunit divisors have ternary representations $21$ and $1211$. At $u=\xi_n$, the six tests in \eqref{forbid} have arguments $\lb(50d/h)$ modulo one. The test $(h,d)=(49,1)$ ends there. For the other five, dividing $50d/h$ by a power of $3$ to put it in $[1,3)$ gives one of
\[
 50/21,\qquad 50/27,\qquad 350/243 .
\]
All three exceed $8/7\ge1+1/h$, so $\jump g_{49}(\xi_n)=1$. No summand of $H$ can jump down at this point, since the valuation argument would give $\Omega(n)\le4$. By \eqref{corner} the corner is upward. Thus admitting both signs in the definition of $\mathcal A$ would invalidate the bound on $\Omega(n)$.

To see which ambiguity the corner count resolves in this argument, take $(1,8)$ in base $8$ and $(3,4)$ in base $2$. Both give $D=8$ and the same scaled exponent $(a+1)c=16$, but the two values of $\alpha$ are $1/8$ and $3/4$. Section~\ref{sec:unsigned} gives a reconstruction that uses neither $\alpha$ nor the sign of a corner. Both arguments concern uniqueness from exact limiting data.

\clearpage
\section{Recovery from unsigned corner locations}\label{sec:unsigned}

We prove Theorem~\ref{th:unsigned}. The example $n=2450$ in Section~\ref{sec:inverse} shows why maximizing $\Omega(n)$ over both kinds of corners fails. Instead we compare the prime valuations associated with each corner. Once the two bases are put on a common scale, the signs of the valuations can be read from the location alone.

\subsection{A common scale}

Write $D=b^a$, $D'=(b')^{a'}$ and $\mathcal C=\mathcal C(G)=\mathcal C(\widetilde G)$. By \eqref{corner} the sum $H$ jumps at every $u\in\mathcal C$. Since the jumps add term by term, at least one summand $g_W$ jumps there. Thus $u$ is an endpoint of a forbidden arc in \eqref{forbid}.

At any endpoint of \eqref{forbid}, take a real representative of $u$. The argument in \eqref{forbid} is an integer at a start and differs from an integer by $L(h)$ at an end. Using $L(h)=\lb((h+1)/h)$, we obtain
\begin{equation}\label{unsigned:eq}
 D^{\ell u}=W^\ell(h_*/d)^aD^z,\qquad
 W\in\V,\quad d,h\mid W,\quad h>1,\quad 1\le\ell\le a,\quad z\in\Z,
\end{equation}
where $h_*=h$ at a start and $h_*=h+1$ at an end. This identity holds even if the endpoint gives no jump in $H$. Applying it to each pattern at a common corner shows that $D^u$ and $(D')^u$ both have a positive integral power in $\mathbb Q$.

By \eqref{special} and the estimate following \eqref{totalopposition}, there are distinct $V_1,V_2\in\mathcal S_x$ for which $u_i=\{(a+1)\log_D V_i\}$ belong to $\mathcal C$. The numbers $1,u_1,u_2$ are linearly independent over $\mathbb Q$. Indeed, clearing denominators in a relation gives
\[
 V_1^{(a+1)n_1}V_2^{(a+1)n_2}=D^m,\qquad n_1,n_2,m\in\Z.
\]
Both $V_i$ are coprime to $D$, so $m=0$. Summing prime valuations gives $n_1+n_2=0$, since $\Omega(V_1)=\Omega(V_2)=\sum_i c_i>0$. As $V_1\ne V_2$, this forces $n_1=n_2=0$. The constant coefficient in the original relation then vanishes.

If $\log D,\log D'$ were linearly independent over $\mathbb Q$, the six exponentials theorem \cite[Theorem~10, p.~146]{wald} applied to this pair and the triple $1,u_1,u_2$ would make at least one of
\[
 D,\quad D',\quad D^{u_1},\quad (D')^{u_1},\quad D^{u_2},\quad (D')^{u_2}
\]
transcendental. All six are algebraic. Thus $\log D'/\log D$ is rational. The prime exponent vectors of $D$ and $D'$ are proportional. Dividing each by the greatest common divisor of its entries gives the same primitive vector. Hence there are integers $B\ge2$ and $A,A'\ge1$ with
\[
 D=B^A,\qquad D'=B^{A'}.
\]
The argument compares two candidates, so we need not know $B$ in advance.

For $x>0$ with $x^t\in\mathbb Q$ for some $t\in\N$, put $v_p(x)=v_p(x^t)/t$. Passing to a common multiple shows that this is well defined. Whenever $B^{tu}\in\mathbb Q$ for some $t\in\N$, define
\[
 \lambda_p(u)=v_p(B^u)\qquad(p\nmid B).
\]
Changing the representative of $u$ multiplies $B^u$ by an integral power of $B$, so neither the domain nor these values change. By \eqref{unsigned:eq} they are defined at every candidate endpoint for either pattern. At an endpoint of the first pattern write $e_p=v_p(W)$. Taking valuations in \eqref{unsigned:eq} and using $d\mid W$ gives
\begin{equation}\label{unsigned:val}
 A\lambda_p(u)=e_p+\frac a\ell\big(v_p(h_*)-v_p(d)\big)
       \ge -(a/\ell-1)e_p .
\end{equation}
Only finitely many valuations are nonzero at a given phase. On the actual corner set define
\[
 \nu(u)=\sum_{p\nmid B}\max\{0,-\lambda_p(u)\}
 \quad (u\in\mathcal C),\qquad C=\sum_{i=1}^r c_i .
\]
Thus $\nu(u)\le(a-1)C/A$. In particular $\nu$ vanishes identically if $a=1$.

\subsection{Choosing primes in separated intervals}\label{sec:windows}

Both constructions below use primes of comparable size. Take $Z=b^N$ with $N$ a large positive integer. As in \eqref{box}, choose disjoint open intervals $I_i\subset(0,\lb(3/2))$ and $0<\eps<1$ so that whenever $x_i\in I_i$,
\begin{equation}\label{unsigned:box}
 \dT{\sum_i n_i x_i}>\eps\qquad
 (\mathbf 0\ne\bn\in\Z^r,\quad |n_i|\le 2a\max_j c_j).
\end{equation}
This requires avoiding only finitely many hyperplanes in a bounded box. Take $\lb p_i-N\in I_i$, so $Z<p_i<3Z/2$. We may require each $p_i$ to lie in a fixed reduced residue class. Indeed, for fixed $Q$ and $(y,Q)=1$ the prime number theorem in arithmetic progressions gives $\pi(x;Q,y)\sim x/(\varphi(Q)\log x)$ \cite[p.~2]{fixedmod}. For $I_i=(s_i,t_i)$, subtracting at $b^{s_i}Z$ and $b^{t_i}Z$ gives $\asymp Z/\log Z$ choices.

Set $V=\prod_i p_i^{c_i}$. By \eqref{unsigned:box} the logarithms of distinct divisors of $V$ differ by more than $\eps$ modulo one. Since $L(h)\le L(Z)\to0$ for $h\mid V$, $h>1$, condition \eqref{near} excludes conflicts in $V$ for large $Z$. Also $(V,b)=1$. As in Lemma~\ref{lem:many}, the nonconstant vectors exclude a fraction $O(L(Z))$ of each section, so $C_{V,k}>1/2$ everywhere.

\subsection{Right endpoints when the minimum exceeds one}

Suppose $a\ge2$. To attain the upper bound for $\nu$ we want $d=V$ and $h_*$ coprime to $V$ in \eqref{unsigned:val}. We therefore use an end with $h=p_1$. Fix an odd prime $q\nmid B$, take $Z>q$ and require $p=p_1\equiv q-1\pmod{q^2}$. This reduced residue class ensures that $v_q(p+1)=1$. Also $(p+1,V)=1$, since $p+1$ is even and less than $2Z$, while every $p_i$ is odd and greater than $Z$.

For each $\ell\in\{1,a-1\}$ consider the arc in \eqref{forbid} for $d=V$ and $h=p$ with endpoints
\begin{equation}\label{unsigned:ends}
 u_-=\frac{\lb V}{a}+\frac{\lb(p/V)+1}{\ell},\qquad
 u_+=u_-+\frac{L(p)}{\ell}.
\end{equation}
The integer $1$ in the numerator selects one of the $\ell$ starting points modulo one. This choice separates tests even when their logarithmic coefficients cancel. When $a=2$ the two choices of $\ell$ coincide.

\smallskip
\noindent\emph{Isolation of the endpoint.}
For another test $(\ell',d',h')$ write $\Phi(u)=\ell'(u-\lb V/a)+\lb(d'/h')$. Then
\[
 \ell \Phi(u_-)=\ell'+\sum_i n_i\lb p_i,\qquad
 n_i=-\ell'(c_i-\one[i=1])+
               \ell\big(v_{p_i}(d')-v_{p_i}(h')\big).
\]
Since $|n_i|\le(\ell+\ell')c_i$, for $\bn\ne\mathbf 0$ we have
$\ell\dT{\Phi(u_-)}\ge\dT{\ell \Phi(u_-)}>\eps$ by \eqref{unsigned:box}.

If $\bn=\mathbf 0$, then $\Phi(u_-)=\ell'/\ell$. Its distance from the integers is at least $1/\ell$ unless $\ell'=t\ell$ for some $t\in\N$. In the latter case the coefficient identities give $d'/h'=(V/p)^t$. At the prime $p$ we obtain $t(c_1-1)\le c_1$. Since $c_1>a\ge2$, this forces $t=1$. Now $d'=Vh'/p\mid V$ implies $h'\mid p$, so $h'=p$ and $d'=V$. This is the original test.

Choose $Z$ large enough that $2aL(Z)<\eps$. For every other test and $u_-\le u\le u_+$,
\[
 \dT{\Phi(u)}
 \ge \dT{\Phi(u_-)}-\ell'|u-u_-|
 >\frac{\eps-aL(Z)}{\ell}>L(Z)\ge L(h').
\]
Thus every other test is inactive in a neighbourhood of $u_+$. By continuity of $C_{V,k}$ the jump of $g_V$ there is $C_{V,k}(u_+)>1/2$.

\smallskip
\noindent\emph{Survival in the sum.}
At this candidate endpoint \eqref{unsigned:val} gives
\begin{equation}\label{unsigned:two}
 \lambda_{p_i}(u_+)=-\frac{a/\ell-1}{A}c_i<0,\qquad
 \lambda_q(u_+)=\frac{a}{A\ell}>0.
\end{equation}
For any summand $g_W$ of the first pattern jumping at $u_+$, the negative valuations force $p_i\mid W$ for every $i$. As $W$ has exactly $r$ distinct prime factors, $q\nmid W$. At a start, both $h_*=h$ and $d$ divide $W$, so \eqref{unsigned:val} would give $\lambda_q(u_+)=0$. Thus no summand jumps down. By \eqref{sum} and \eqref{corner},
\[
 \jump H(u_+)\ge V^{-1/a}\jump g_V(u_+)>0,\qquad u_+\in\mathcal C.
\]

\smallskip
\noindent\emph{Recovery from the valuations.}
The endpoint with $\ell=1$ attains
\[
 M=\max_{u\in\mathcal C}\nu(u)=(a-1)C/A>0.
\]
Consequently $\nu$ vanishes identically exactly when the minimum exponent is one. The two patterns therefore belong to the same case.

At any maximizer, choose a summand $g_W$ that jumps there. Both inequalities in
\[
 \nu(u)\le\frac{a/\ell-1}{A}\sum_{p\nmid B}e_p
       \le\frac{a-1}{A}C
\]
are equalities. The second gives $\ell=1$ and $(W,B)=1$. Each prime of $W$ must then contribute $(a-1)e_p/A$ to $\nu(u)$. By \eqref{unsigned:val}, $v_p(d)=e_p$ and $v_p(h_*)=0$ at each such prime. In particular $d=W$, $(h_*,W)=1$, and the multiset of absolute values of the negative valuations is
\begin{equation}\label{unsigned:negative}
 \big\{(a-1)c_i/A:1\le i\le r\big\}.
\end{equation}
Its cardinality gives $r$.

Let $\delta$ be the least positive value of $\lambda_p(u)$ as $u$ ranges over all maximizers and $p$ over all primes not dividing $B$. All such positive values are integer multiples of $a/A$, and \eqref{unsigned:two} with $\ell=1$ attains $a/A$. Thus $\delta=a/A$.

Next let $\sigma$ be the least positive value over all primes $p\nmid B$ and all corners with exactly $r$ negative valuations. All $r$ primes of a contributing $W$ must account for these negative valuations. Hence a prime $p$ with $\lambda_p(u)>0$ lies outside $W$, and a start is impossible. At an end we have
\[
 \lambda_p(u)=\frac{a}{A\ell}v_p(h+1)\ge\frac{\delta}{a-1},
\]
since any negative valuation forces $\ell<a$. Equality is attained in \eqref{unsigned:two} with $\ell=a-1$. We conclude that
\[
 a=1+\delta/\sigma,\qquad A=a/\delta,\qquad b=B^{A/a}.
\]
These values are shared by both candidates. Multiplying the entries in \eqref{unsigned:negative} by $A/(a-1)$ gives the higher exponents with their multiplicities.

\subsection{Odd exponents at corners when the minimum is one}

Suppose now that $a=a'=1$. The surviving points from \eqref{special} have the form $\{\log_D V^2\}$. They yield the valuations $2c_i/A$. To recover $A$ we shall construct corners giving $(2c_i-1)/A$.

Fix a finite list of mixed patterns with minimum one in the same base $D=b$, including the first pattern. For now the list may consist of this pattern alone. Choose the primes as in Section~\ref{sec:windows}, subject to the restrictions below, and put
\[
 V=\prod_i p_i^{c_i},\qquad h_0=\prod_i p_i^{c_i-1},\qquad
 n=Vh_0=\prod_i p_i^{2c_i-1},\qquad u=\{\log_D n\}.
\]
Since $\ell=1$, the test $h=h_0$, $d=1$ for $V$ starts at $u$. Every test for $V$ has argument $\lb(h_0d/h)$ modulo one there. Its coefficients are $c_i-1+v_{p_i}(d)-v_{p_i}(h)$, of absolute value at most $2c_i-1$. If any is nonzero, \eqref{unsigned:box} excludes the test near $u$. Otherwise $h=h_0d$ and the arc starts at $u$. Hence $\jump g_V(u)=-C_{V,k}(u)<0$. We now choose the primes so as to control possible upward jumps.

\smallskip
\noindent\emph{Congruence conditions.}
We require $nD^j-1$ to be composite for every integer $j\ge0$. For $D>2$, fix a prime divisor $q$ of $D-1$ and take all $p_i\equiv1\pmod q$. Then $q$ divides every $nD^j-1$, which exceeds $q$ for large $Z$.

For $D=2$ use the following covering congruences. The moduli are those used in the classical construction for the plus sign, as recalled in \cite[p.~206]{izotov}. The residues here are for the minus sign.
\[
\begin{array}{c|rrrrrrr}
 q&3&5&17&257&65537&641&6700417\\
 T&2&4&8&16&32&64&64\\
 s&0&1&3&7&15&31&63
\end{array}
\]
The moduli are pairwise coprime. In each column $2^{T/2}\equiv-1\pmod q$, the last two cases following from $2^{32}+1=641\cdot6700417$. Thus $2$ has order $T$ since $T$ is a power of two. The classes $j\equiv s\pmod T$ cover all nonnegative integers. The first six correspond to $v_2(j+1)=0,\ldots,5$, and the last covers $64\mid j+1$.

Since $2c_1-1$ is odd, choose $0\le r_q<T$ with $(2c_1-1)r_q\equiv-s\pmod T$. Require $p_1\equiv2^{r_q}\pmod q$ and $p_i\equiv1\pmod q$ for $i>1$. In the indicated class,
\[
 n2^j\equiv 2^{(2c_1-1)r_q+j}\equiv1\pmod q .
\]
For large $Z$ this gives a proper divisor of $n2^j-1$. The Chinese remainder theorem gives one fixed reduced residue class for each prime. In both cases Section~\ref{sec:windows} leaves $\gg(Z/\log Z)^r$ tuples.

\smallskip
\noindent\emph{Restrictions on upward jumps.}
We can choose a tuple such that, for every pattern on the list, whenever a summand $g_W$ jumps up at $u$, each test ending there satisfies
\begin{equation}\label{unsigned:prune}
 nD^j=(W/d)(h+1),\qquad j\ge0,\qquad p_i\nmid h+1\quad(1\le i\le r).
\end{equation}
The equation follows from \eqref{unsigned:eq}, and $j\ge0$ follows from $(n,D)=1$ and integrality of the right side. For the last assertion we distinguish three cases.

If $(h,d)=1$, then $h\mid W/d$, so $h\mid nD^j$. If $p_i\mid h+1$, then $p_i\nmid h$. Fix the other $r-1$ primes. Every prime divisor of $h$ is now among those primes or divides $D$. Write $E$ for the largest exponent on the list and $\omega(D)$ for the number of distinct prime factors of $D$. Since $h\mid W$, there are at most $(E+1)^{r-1+\omega(D)}$ possibilities for $h$, independently of $j$. For each, $h+1\ll Z^{O(1)}$. If $h+1$ has $t$ distinct prime factors exceeding $Z$, then $Z^t\le h+1$, so $t=O(1)$. Thus only $O(1)$ choices for $p_i$ must be discarded for each choice of the other primes. Summing over $i$ removes $O((Z/\log Z)^{r-1})$ tuples. This is of lower order than the number available, also for $r=1$.

If $(h,d)>1$ and $h$ is composite, let $q$ be a common prime factor. Then $h/q>1$, so $(h/q,d/q)$ gives another test. The ratio $d/h$ is unchanged and $L$ is strictly decreasing, so the new arc has the same start and is longer. The original end lies in its interior, precluding a jump there.

Finally suppose $h$ is prime and $h\mid d$. If $p_i\mid h+1$, then $h$ is large and odd. Thus $h\ge2p_i-1>\max\{D,p_1,\ldots,p_r\}$. If $W/d>1$, choose a prime $q\mid W/d$. It divides $nD^j$, so $q<h$. The pair $h'=q$, $d'=dq/h$ is allowed since $h\mid d$ and $dq\mid W$. It gives the same ratio $d'/h'=d/h$ and a longer arc, again precluding a jump. If $W=d$, then $h=nD^j-1$ contradicts the congruence conditions. This proves \eqref{unsigned:prune}.

\smallskip
\begin{samepage}
\noindent\emph{Recovering the scale.}
First take just the original pattern on the list. If a summand $g_W$ jumped up at $u$, we would have $v_{p_i}(W)\ge2c_i-1$ for all $i$ by \eqref{unsigned:prune}, giving
\[
 C=\Omega(W)\ge 2C-r>C
\]
since $c_i\ge2$ and $r>0$. Thus the downward jump survives in $H$ and $u\in\mathcal C$.
\end{samepage}

By \eqref{unsigned:val} every $\lambda_p(u)$ with $u\in\mathcal C$ and $p\nmid B$ belongs to both $A^{-1}\Z$ and $(A')^{-1}\Z$. The new corner gives $(2c_i-1)/A$, while \eqref{special} and \eqref{totalopposition} give $2c_i/A$ for the same exponents, possibly at different primes. Subtracting yields $1/A\in(A')^{-1}\Z$. Hence $A'/A$ is an integer. Reversing the roles of the patterns gives $A=A'$, so $D=D'$.

\smallskip
\noindent\emph{Comparing the higher exponents.}
Now that the bases agree, choose a fresh tuple for the first pattern with both patterns on the list. The preceding argument shows that its point $u$ is a corner of $G$, hence also of $\widetilde G$. Take a summand for the second pattern that jumps there. If it jumps down, the start identity $nD^j=(W/d)h$ implies $2c_i-1\le2v_{p_i}(W)$ and therefore $v_{p_i}(W)\ge c_i$. If it jumps up, \eqref{unsigned:prune} gives the stronger bound $v_{p_i}(W)\ge2c_i-1$. Consequently
\[
 C'=\sum_{j=1}^{r'}c'_j=\Omega(W)\ge\sum_{i=1}^{r}v_{p_i}(W)\ge C.
\]
Interchanging the two patterns gives equality. No other prime divides $W$, and $v_{p_i}(W)=c_i$ for every $i$. Thus the higher exponent multisets agree.

\subsection{Completion of the proof}

We have used only the common corner set to obtain the base, the minimum exponent and the multiset of higher exponents. To see where the mean enters, keep these parameters fixed. The comparison in Section~\ref{sec:inverse} gives
\[
 \int_{\T}G_k-\int_{\T}G_{k+1}
 \ \ge\ \frac1S\sum_{V\in\V}V^{-1/a} L(V)\int_{\T^k}H_{V,k}>0 .
\]
Indeed, $L(V)>0$ and at least one integral on the right is positive because $\int_\T G_k>0$. Thus equal means force $k=k'$. This proves Theorem~\ref{th:unsigned}.\hfill\qedsymbol

\section*{Acknowledgments}
This work was supported by the National Natural Science Foundation of China (No. 12401441) and the Natural Science Foundation of Hunan Province (No. 2025JJ60010).

\end{document}